\documentclass[11pt,a4paper]{article}
\ifdefined\pdfminorversion\pdfminorversion=7\fi
\usepackage[margin=1in]{geometry}
\usepackage[T1]{fontenc}
\usepackage{lmodern}
\usepackage{microtype}
\usepackage{amsmath,amssymb,amsthm,bm,mathtools}
\usepackage{booktabs,array,enumitem,graphicx}
\usepackage[section]{placeins}
\IfFileExists{bbm.sty}{\usepackage{bbm}}{%
  \providecommand{\mathbbm}{\mathbf}}
\allowdisplaybreaks[1]
\usepackage{float}
\usepackage{multirow}
\usepackage[authoryear,round]{natbib}
\floatstyle{ruled}
\newfloat{algorithm}{tbp}{loa}
\floatname{algorithm}{Algorithm}
\graphicspath{{figures/}{../figures/}}
\usepackage[colorlinks=true,linkcolor=black,citecolor=blue,urlcolor=blue]{hyperref}
 
\setlist[itemize]{leftmargin=2em,itemsep=0.25em,topsep=0.25em}
\setlist[enumerate]{leftmargin=2em,itemsep=0.25em,topsep=0.25em}
\theoremstyle{plain}
\newtheorem{theorem}{Theorem}
\newtheorem{proposition}{Proposition}
\newtheorem{lemma}{Lemma}
\newtheorem{corollary}{Corollary}
\theoremstyle{definition}
\newtheorem{definition}{Definition}
\newtheorem{assumption}{Assumption}
\theoremstyle{remark}
\newtheorem{remark}{Remark}

\newcommand{\Var}{\operatorname{Var}}

\newcommand{\FP}{\operatorname{FP}}
\newcommand{\FN}{\operatorname{FN}}
\newcommand{\TP}{\operatorname{TP}}

\title{A Structured Variational Bayes Method for Sparse Linear Regression: Theory and Computation}

\date{\today}
\author{Qin Huang$^{1,2}$, He Zhang$^1$ and Hai Zhang$^{1,3}$ \\
~ \\
$^1$ Department of Mathematics, HKUST, Clear Water Bay, Kowloon, Hong Kong\\
$^2$ College of Data Science, Jiaxing University, Jiaxing, Zhejiang, China\\
$^3$ HKUST Shenzhen-HongKong Collaborative Innovation Research Institute, Shenzhen, China
}

\begin{document}
\maketitle
\footnotetext[1]{Email: haizhang@ust.hk}
\begin{abstract}
We propose a structured variational Bayes method for variable selection and
parameter estimation in high-dimensional sparse linear regression. The method uses a hierarchical
point-mass spike-and-slab prior and maximizing the evidence lower bound over
each factor in turn yields closed-form coordinate ascent updates. Under unit-variance Gaussian noise and
conditions on the prior and the design matrix, we show that, with high
probability, the computed variational posterior concentrates around the true
coefficient vector at a near-minimax rate, and its mean attains the
same rate. These guarantees apply to the output of the algorithm whenever its
evidence lower bound is within a specified gap of the supremum, without
requiring a global maximizer. Thresholding the mean gives a selection rule whose
$F_1$-score is bounded below by a quantity tending to one as the
signal-to-noise ratio grows.  In simulations where the support is small relative to the
sample size and the predictors are weakly correlated, the method yields fewer false positives, higher
$F_1$-scores, and smaller estimation errors than cross-validated Lasso at
lower computational cost; these advantages diminish for denser supports and
strongly correlated predictors. Its accuracy differs little from that of an
existing variational method with Laplace slabs, while it is substantially
faster.
\end{abstract}


\section{Introduction}\label{sec:intro}

We consider the linear regression model with additive Gaussian noise
\begin{equation} \label{eq-model}
    \mathbf Y=\mathbf X\boldsymbol\beta+\boldsymbol\varepsilon,
\qquad
\boldsymbol\varepsilon\sim\mathcal N(\mathbf0,\mathbf I_n),
\end{equation}
where $\mathbf Y\in\mathbb R^n$ is the response vector,
$\mathbf X\in\mathbb R^{n\times d}$ is a given design matrix,
and $\boldsymbol\beta\in\mathbb R^d$ is the regression vector. The observations
are generated from a fixed but unknown sparse vector $\boldsymbol\beta_0$ with
support $S_0:=\operatorname{supp}(\boldsymbol\beta_0)$ and sparsity
$s_0:=|S_0|$. Throughout, $1\le s_0\le s_n$ for a deterministic sequence of
positive integers $s_n$, and we focus on the sparse high-dimensional regime
\begin{equation} \label{eq-sparse}
s_n\log d<n<d.
\end{equation}
We refer to $s_0\log d/n$ as the sparsity-to-sample-size ratio.

Penalizing the number of nonzero coefficients targets the support directly, but finding the sparsest
coefficient vector that fits the data to a given accuracy is NP-hard in general \citep{natarajan1995}. The Lasso \citep{tibshirani1996} relaxes the $\ell_0$ penalty to the convex $\ell_1$ norm, but the
two problems are generally not equivalent. The relaxation is exact under conditions on the design matrix and the sparsity level, such as restricted isometry and related conditions \citep{candes2005decoding,candes2006robust,donoho2006}. In noisy regression, the Lasso introduces shrinkage bias \citep{zhang2008}, and
its model-selection consistency depends on conditions such as irrepresentability \citep{zhao2006}. Adaptive weights \citep{zou2006} and
nonconvex penalties \citep{fan2001,zhang2010} mitigate the shrinkage bias.

Bayesian variable selection addresses the $\ell_0$ formulation directly through
point-mass spike-and-slab priors \citep{mitchell1988,castillo2012,castillo2015}, under which
each coefficient is exactly zero with positive prior probability. In the
activation representation $\beta_j=z_jw_j$ \citep{kuo1998}, the binary indicator $z_j$
determines activation, and $w_j$ is the coefficient given activation. If the
indicators are independent with prior activation probability $\eta\in(0,1)$,
then
$-\log\Pi(\boldsymbol z)=\|\boldsymbol z\|_0\log\{(1-\eta)/\eta\}-d\log(1-\eta)$,
so the prior penalizes the number of active coefficients exactly as the
$\ell_0$ penalty does, whereas coefficient magnitudes are regularized only
through the slab prior on $\boldsymbol w$. In signal processing, the same
construction is the Bernoulli--Gaussian model \citep{kormylo1982}, and
Gaussian priors with coordinate-specific precisions underlie sparse Bayesian
learning and Bayesian compressive sensing \citep{tipping2001,ji2008}. The
difficulty is computational: the posterior involves up to $2^d$ supports,
Markov chain Monte Carlo methods can mix slowly in such model spaces
\citep{yang2016,griffin2021}, and deterministic alternatives such as the EM
algorithm of \citet{rockova2014}, which uses a continuous Gaussian spike, return a posterior mode. Variational Bayes (VB)
instead approximates the posterior within a tractable family of distributions
\citep{wainwright2008,blei2017}.

Variational approximations of spike-and-slab posteriors were developed by
\citet{titsias2011} and \citet{carbonetto2012}, who approximate each pair of
an indicator and its coefficient jointly, and by \citet{ormerod2017}, who keep
all coefficients in one multivariate Gaussian factor; \citet{huang2016} modify
the updates of \citet{carbonetto2012}. These methods use Gaussian slabs with a
common variance, which provide closed-form coordinate updates. For the exact
posterior, however, Gaussian slabs can excessively shrink large coefficients, 
and optimal recovery has been established for slabs with tails at least as
heavy as those of the Laplace distribution \citep{castillo2012,castillo2015}.
\citet{rayszabo2022} therefore use Laplace slabs, whose updates require
numerical optimization, and found coordinate ascent to be sensitive to the
order in which the variables are updated. This approach has been extended to
logistic regression \citep{rayszaboclara2020}, and \citet{ge2025} use group
spike-and-slab priors whose slabs are scale mixtures of Gaussians, including
multivariate $t$ slabs obtained by Gamma mixing. A different variational
approach to variable selection is the sum-of-single-effects model of
\citet{wang2020susie}.

General theory for variational posteriors was developed for parametric models
by \citet{wang2019} and for high-dimensional and nonparametric models by
\citet{pati2018,alquier2020,yang2020,zhang2020}; these results rely on prior
mass and testing conditions or on tempered likelihoods. For sparse linear
regression, \citet{rayszabo2022} derived oracle contraction rates for the global
minimizer of the KL divergence under compatibility conditions, by transferring
exponential bounds for the exact posterior \citep{castillo2015} to the
variational approximation, and the results of \citet{rayszaboclara2020} and
\citet{ge2025} also concern the global minimizer. Results for the output of
an algorithm are fewer: \citet{ormerod2017} analyze the iterates of their
algorithm and prove model selection consistency for fixed $d<n$, and
\citet{huang2016} prove selection consistency for their algorithm when $d$
grows exponentially with $n$. \citet{mukherjee2022} give conditions under
which the naive mean-field approximation of the log-normalizing constant is
correct to leading order, and \citet{qiu2023} shows that it can fail for i.i.d.\ Gaussian designs when $n$
and $d$ grow proportionally; we work in the sparse regime \eqref{eq-sparse}. The convergence of coordinate ascent variational
inference (CAVI) itself has been studied in the two-block case under general conditions by
\citet{bhattacharya2025}, for community detection by \citet{zhangzhou2020},
and for spike-and-slab regression with $d\le n$ by \citet{pati2026}, who
establishes local stability of sequential updates.

In this paper, we propose and analyze activation-based VB (Activation-VB), a VB method for
model~\eqref{eq-model} built on a hierarchical point-mass spike-and-slab prior
in which every coefficient has its own slab mean and precision. The variational
family factorizes across coordinates but keeps the slab factor conditional on
the activation indicator. Our contributions are as follows.
\begin{itemize}
\item \emph{Heavy-tailed slabs with closed-form computation.} The marginal slab
of the prior has polynomial tails, as recommended by the results for the
exact posterior, while conditional conjugacy keeps all CAVI updates in closed form
(Algorithm~\ref{alg:cavi}). The Laplace slabs of \citet{rayszabo2022} instead
require numerical optimization, and in our simulations activation-based VB is
$2.7$ to $5.1$ times faster than their method at similar accuracy.
\citet{ge2025} obtain closed-form updates for Gamma-mixed slabs by parameter
expansion; here each coefficient also has its own slab mean.
\item \emph{Guarantees for the computed solution.} For unit noise variance,
under a calibration of the prior activation probability and a sparse singular
value condition on the design matrix, the computed variational
distribution concentrates on an $\ell_2$-ball around $\boldsymbol\beta_0$ whose
radius is a constant multiple of $\sqrt{s_0\log d/n}$, and its mean lies within
that radius, with probability at least $1-3/d$ (Theorem~\ref{thm:main}). This radius
matches the minimax rate over $s_0$-sparse vectors up to the replacement of
$\log(d/s_0)$ by $\log d$. The result holds on the event
that the ELBO of the computed distribution is within a
multiple of $s_0\log d$ of its supremum; it therefore covers the output of the
algorithm and not only a global maximizer of the ELBO, which is the object of
the variational theory cited above. Unlike the algorithm-specific results of
\citet{ormerod2017} and \citet{huang2016}, which concern fixed $d<n$ and selection
consistency, respectively, it gives a near-minimax estimation rate and applies to any update
scheme. The bounds are nonasymptotic, with explicit constants.
\item \emph{Variable selection.} Thresholding the variational posterior mean
yields a selected set whose $F_1$-score is bounded below by a quantity that
tends to one as the signal-to-noise ratio grows (Theorem~\ref{thm:support}).
In comparison, \citet{rayszabo2022} bound the number of nonzero coordinates
under the variational posterior, which controls false positives but not false
negatives.
\item \emph{A direct proof.} The proof compares the ELBO of the computed
distribution with that of an explicit oracle distribution in the variational
family. Because the Gaussian log-likelihood is quadratic, the noise enters
this comparison only through the variational mean, which gives a
distributional analogue of the basic inequality for the Lasso
\citep[Chapter~6]{buhlmann2011}; a change-of-measure argument controls the model size, and
the product structure of the variational family converts prediction error into
$\ell_2$-error. The argument uses neither contraction of the exact posterior,
as in \citet{rayszabo2022}, nor testing conditions or tempered likelihoods, as
in the general theory above, and is close in spirit to PAC-Bayesian analyses
of exponentially weighted aggregates \citep{dalalyan2008}.
\item \emph{Numerical evidence.} When the sparsity-to-sample-size ratio is small
and the predictors are weakly correlated, activation-based VB gives fewer false
positives and higher $F_1$-scores than two cross-validated Lasso procedures, at
a lower computational cost. The advantage disappears for dense supports and
strongly correlated predictors, where diagnostics indicate a large optimization
gap (Section~\ref{sec:experiments}).
\end{itemize}

Section~\ref{sec:model} presents the prior, the variational family, the
algorithm, and the theoretical results. Section~\ref{sec:experiments} reports
the numerical experiments, and Section~\ref{sec:conclusion} concludes. The
derivation of the updates, the proofs, and the tables of numerical results are
given in Appendices~\ref{VBI}--\ref{app:tables}.

\paragraph{Notation.}
For $\boldsymbol u\in\mathbb R^d$, $\|\boldsymbol u\|_q$ is the $\ell_q$-norm,
$\operatorname{supp}(\boldsymbol u)=\{j:u_j\ne0\}$,
$\|\boldsymbol u\|_0=|\operatorname{supp}(\boldsymbol u)|$, and
$\boldsymbol u_S$ is the subvector indexed by $S\subseteq\{1,\ldots,d\}$. The
columns of $\mathbf X$ are $\mathbf x_1,\ldots,\mathbf x_d$, and $\mathbf X_S$
is the submatrix with columns in $S$. Throughout, the design matrix is normalized so
that
\begin{equation}\label{eq:normalization}
\max_{1\le j\le d}\|\mathbf x_j\|_2=\sqrt n.
\end{equation}
This is not a restriction, since
$\mathbf X\boldsymbol\beta=(\mathbf X\mathbf D)(\mathbf D^{-1}\boldsymbol\beta)$
for every positive diagonal matrix $\mathbf D$; it fixes the scale on which
$\boldsymbol\beta_0$, the prior, and the signal and threshold conditions are
expressed. For an integer $k\ge1$,
\[
\sigma_{\min}(\mathbf X;k)
:=\inf\left\{\frac{\|\mathbf X\mathbf h\|_2}{\sqrt n\,\|\mathbf h\|_2}:
\mathbf h\in\mathbb R^d\setminus\{\mathbf0\},\ \|\mathbf h\|_0\le k\right\}
\]
is the smallest normalized $k$-sparse singular value of $\mathbf X$. We write
$\mathbb P_{\boldsymbol\beta_0}$ and $\mathbb E_{\boldsymbol\beta_0}$ for
probability and expectation when $\mathbf Y$ follows \eqref{eq-model} with
$\boldsymbol\beta=\boldsymbol\beta_0$, and $\mathbb E_Q$ for expectation over
the parameters under a distribution $Q$ with $\mathbf Y$ held fixed. Further,
$\mathbbm 1_A$ is the indicator of $A$, $\delta_0$ the point mass at zero,
$\mathbf 1$ the vector of ones, $\psi$ the digamma function, and
$\operatorname{KL}(Q\parallel P)$ the Kullback--Leibler divergence. The constants
$C_{1},\ldots,C_{4}$, $L_\star$, and $M_\star$ introduced below do not depend
on $n$, $d$, or $\boldsymbol\beta_0$.

\section{Activation-Based VB: Method and Theory}\label{sec:model}

\subsection{Prior and Variational Family}\label{sec:prior}

Write $\beta_j=z_jw_j$ with $z_j\in\{0,1\}$ and $w_j\in\mathbb R$, so that
$z_j=0$ produces the point mass at zero. Independently for $j=1,\ldots,d$, the
prior is
\begin{equation}\label{eq:prior}
\begin{aligned}
z_j\mid\pi_j&\sim\operatorname{Bernoulli}(\pi_j),
&\qquad
\pi_j&\sim\operatorname{Beta}(a_\pi^0,b_\pi^0),\\
w_j\mid(\mu_j,\alpha_j)&\sim\mathcal N(\mu_j,\alpha_j^{-1}),
&\qquad
\mu_j&\sim\mathcal N\bigl(m_\mu^0,(\tau_\mu^0)^{-1}\bigr),
\qquad
\alpha_j\sim\operatorname{Gamma}(a_\alpha^0,b_\alpha^0),
\end{aligned}
\end{equation}
where $\pi_j$, $\mu_j$, and $\alpha_j$ are mutually independent and the Gamma
distribution is parameterized by shape and rate, so that
$\bar\alpha:=a_\alpha^0/b_\alpha^0$ is the prior mean of $\alpha_j$. The slab
hyperparameters $a_\alpha^0,b_\alpha^0,\tau_\mu^0>0$ and $m_\mu^0\in\mathbb R$
are fixed, whereas $a_\pi^0,b_\pi^0>0$ may depend on $d$. We write $\Pi$ for
the prior on
$\boldsymbol\Theta=(\boldsymbol z,\boldsymbol\pi,\boldsymbol w,\boldsymbol\mu,\boldsymbol\alpha)$
and $\Pi(\cdot\mid\mathbf Y)$ for the posterior, and we use the same symbols
for the induced distributions of $\boldsymbol\beta$; $p(\mathbf Y\mid\boldsymbol\Theta)$
is the $\mathcal N(\sum_jz_jw_j\mathbf x_j,\mathbf I_n)$ density and $p(\mathbf Y)$
the marginal likelihood. Integrating out $\alpha_j$
and $\mu_j$ gives a marginal slab with polynomial tails, which are heavier than
those of the Laplace slab and thus meet the tail condition of
\citet{castillo2012} and \citet{castillo2015}. Integrating out $\pi_j$ gives the prior activation
probability $\eta:=a_\pi^0/(a_\pi^0+b_\pi^0)$, the same for all coordinates;
the coordinate-specific variables $\pi_j$ preserve conjugate updates.

\begin{assumption}[Prior calibration]\label{ass:inclusion}
The prior activation probability satisfies
$C_{1}^{-1}d^{-\kappa}\le\eta\le C_{1}d^{-\kappa}$, where $\kappa>1$ and
$C_{1}\ge1$ are constants independent of $n$, $d$, and $s_0$.
\end{assumption}

Under the upper bound, the prior probability that at least $s$ coordinates are
active is at most $\binom ds\eta^s\le(d\eta)^s\le\exp\{-s[(\kappa-1)\log d-\log C_{1}]\}$,
so large models receive exponentially small prior mass. Under the lower bound,
since $\log(1-\eta)\ge-2\eta$ for large $d$, the prior probability
$\eta^{s_0}(1-\eta)^{d-s_0}$ of the true support is at least
$\exp\{-(\kappa\log d+\log C_{1})s_0-2C_{1}d^{1-\kappa}\}$.
For example, $a_\pi^0=1$ and $b_\pi^0=d^{\kappa}$ give the $\operatorname{Beta}(1,d^{\kappa})$
hyperprior of \citet{castillo2012}, which \citet{rayszabo2022} also use.
Remark~\ref{rem:role-inclusion} explains why a calibration of this type is
needed, and Section~\ref{sec:experiments} examines a prior that violates it.

\begin{assumption}[Slab mean]\label{ass:slab}
The true vector satisfies
$\|\boldsymbol\beta_{0,S_0}-m_\mu^0\mathbf1\|_2^2\le C_{2}s_0\log d$, where
$C_{2}>0$ is a constant independent of $n$, $d$, and $s_0$.
\end{assumption}

Assumption~\ref{ass:slab} bounds the average squared distance between the prior
slab mean and the true active coefficients by $C_{2}\log d$. From now on,
$\boldsymbol\beta_0$ denotes any vector with $1\le s_0\le s_n$ that satisfies
Assumption~\ref{ass:slab}. The constants and the thresholds on $d$ in our
results do not depend on $n$ or $\boldsymbol\beta_0$, so all bounds hold
uniformly over this class.

We approximate $\Pi(\cdot\mid\mathbf Y)$ by distributions of the structured
mean-field form
\begin{equation}\label{eq:family}
	Q(d\boldsymbol{\Theta}) = \prod_{j=1}^d Q(dz_j)Q(d\pi_j)Q(d\mu_j)Q(d\alpha_j) Q(dw_j\mid z_j,\mu_j,\alpha_j),
\end{equation}
in which the active branch $Q(dw_j\mid z_j=1,\mu_j,\alpha_j)=Q(dw_j\mid z_j=1)$
does not depend on $(\mu_j,\alpha_j)$, and we write $\mathcal Q$ for this
family of distributions. This structure restriction is all we impose: the
distributions of the factors are not chosen in advance but derived from the
maximization of the ELBO (Section~\ref{sec:updates}). We write $p(\cdot)$ for
the densities of the prior \eqref{eq:prior} and
\[
q(\boldsymbol\Theta)=\prod_{j=1}^d q(z_j)\,q(\pi_j)\,q(\mu_j)\,q(\alpha_j)\,
q(w_j\mid z_j,\mu_j,\alpha_j)
\]
for the density of $Q\in\mathcal Q$, where $q(z_j)$ is a probability mass
function and the other factors are densities. The ELBO of
$Q\in\mathcal Q$ is
\begin{equation}\label{eq:elbo}
\operatorname{ELBO}(Q)
=\mathbb E_Q[\log p(\mathbf Y\mid\boldsymbol\Theta)]
-\operatorname{KL}(Q\parallel\Pi)
=\log p(\mathbf Y)-\operatorname{KL}(Q\parallel\Pi(\cdot\mid\mathbf Y)),
\end{equation}
where the dependence on the fixed data $\mathbf Y$ is suppressed from the
notation. Maximizing the ELBO over $\mathcal Q$ is therefore equivalent to
minimizing the KL divergence to the posterior \citep{blei2017}. In terms of
the densities,
\begin{equation}\label{eq:elbo-explicit}
\begin{aligned}
\operatorname{ELBO}(Q)
={}&\mathbb E_Q\bigl[\log p(\mathbf Y\mid\boldsymbol\Theta)\bigr]
+\sum_{j=1}^d\mathbb E_Q\Bigl[\log\frac{p(z_j\mid\pi_j)\,p(\pi_j)\,p(\mu_j)\,p(\alpha_j)}
{q(z_j)\,q(\pi_j)\,q(\mu_j)\,q(\alpha_j)}\Bigr]\\
&+\sum_{j=1}^d\mathbb E_Q\Bigl[\log\frac{p(w_j\mid\mu_j,\alpha_j)}
{q(w_j\mid z_j,\mu_j,\alpha_j)}\Bigr].
\end{aligned}
\end{equation}

\subsection{Algorithm}\label{sec:updates}

CAVI maximizes the ELBO \eqref{eq:elbo-explicit} over one factor of $q$ at a
time, with the other factors fixed at their current values. Since the factors
change during the iterations, we indicate the distribution of each expectation
by a subscript: $\mathbb E_{q(\theta)}$ denotes expectation under the current
factor of a single variable $\theta$, $\mathbb E_{q_{-\theta}}$ expectation
under the current factors of all variables other than $\theta$, and
$\mathbb E_Q[\,\cdot\mid z_j=c]$ expectation under the current $Q$ given
$z_j=c\in\{0,1\}$. We write $\gamma_j:=Q(z_j=1)$; since $z_j\in\{0,1\}$,
$q(z_j)$ is the $\operatorname{Bernoulli}(\gamma_j)$ mass function for every
$Q\in\mathcal Q$.

\paragraph{Inactive branch and reduced ELBO.}
When $z_j=0$, the likelihood does not depend on $w_j$, so the inactive branch
$q(w_j\mid z_j=0,\mu_j,\alpha_j)$ enters \eqref{eq:elbo-explicit} only through
$-(1-\gamma_j)$ times its expected KL divergence from the conditional prior.
This term is maximized by the conditional prior (Appendix~\ref{app:vb-inactive}),
as in the paired mean-field approximation of \citet{titsias2011},
\begin{equation}\label{eq:inactive}
q(w_j\mid z_j=0,\mu_j,\alpha_j)=p(w_j\mid\mu_j,\alpha_j),
\end{equation}
which does not depend on the other factors and therefore stays fixed
throughout the iterations. With \eqref{eq:inactive}, the last sum in
\eqref{eq:elbo-explicit} vanishes on the branch $z_j=0$, and the ELBO reduces to
\begin{equation}\label{eq:elbo-reduced}
\begin{aligned}
\operatorname{ELBO}(Q)
={}&\mathbb E_Q\bigl[\log\bar p(\mathbf Y,\boldsymbol\Theta)\bigr]\\
&-\sum_{j=1}^d\mathbb E_Q\bigl[\log q(z_j)+\log q(\pi_j)+\log q(\mu_j)
+\log q(\alpha_j)+z_j\log q(w_j\mid z_j=1)\bigr],
\end{aligned}
\end{equation}
where, in the log-joint density, the slab prior density
$p(w_j\mid\mu_j,\alpha_j)$ enters only on the active branch:
\begin{equation}\label{eq:pbar}
\begin{aligned}
\log\bar p(\mathbf Y,\boldsymbol\Theta)
:={}&\log p(\mathbf Y\mid\boldsymbol\Theta)\\
&+\sum_{j=1}^d\bigl\{\log p(z_j\mid\pi_j)+\log p(\pi_j)+\log p(\mu_j)
+\log p(\alpha_j)+z_j\log p(w_j\mid\mu_j,\alpha_j)\bigr\}.
\end{aligned}
\end{equation}

\paragraph{Factor forms.}
Each update below returns a factor of the form
\begin{align*}
	z_j &\sim \operatorname{Bernoulli}(\gamma_j),
	& \pi_j &\sim \operatorname{Beta}(a_{\pi,j},b_{\pi,j}), \\
	\mu_j &\sim \mathcal N(m_{\mu,j},v_{\mu,j}),
	& \alpha_j &\sim \operatorname{Gamma}(a_{\alpha,j},b_{\alpha,j}), \\
	w_j \mid (z_j=1) &\sim \mathcal N(\xi_j,\sigma_j^2),
	& w_j \mid (z_j=0,\mu_j, \alpha_j) &\sim \mathcal N(\mu_j,\alpha_j^{-1}),
\end{align*}
where $\gamma_j\in[0,1]$ is the activation probability, $\xi_j\in\mathbb R$ and
$\sigma_j^2>0$ are the mean and variance of the active slab, and all other
shape, rate, and variance parameters are positive. Variational parameters
carry the index $j$, and prior hyperparameters carry the superscript $0$.
Under $Q\in\mathcal Q$ with these factors, the coefficients $\beta_j=z_jw_j$
are independent with
\begin{equation}\label{eq:marginal}
\beta_j\sim(1-\gamma_j)\delta_0+\gamma_j\mathcal N(\xi_j,\sigma_j^2),
\qquad
\mathbb E_Q[\beta_j]=\gamma_j\xi_j.
\end{equation}
This is the form of the mean-field family of \citet{rayszabo2022}; here it is
the marginal of a family on all of $\boldsymbol\Theta$.
Each update depends on the other factors only through the current expectations
\begin{equation}\label{eq:log-odds}
\begin{gathered}
	\mathbb E_{q(z_j)}[z_j]=\gamma_j,\qquad
	\mathbb E_Q[w_j\mid z_j=1]=\xi_j,\qquad
	\mathbb E_Q[w_j^2\mid z_j=1]=\xi_j^2+\sigma_j^2,\\
	\mathbb E_{q(\mu_j)}[\mu_j]=m_{\mu,j},\qquad
	\overline{\mu_j^2} := \mathbb E_{q(\mu_j)}[\mu_j^2]=m_{\mu,j}^2+v_{\mu,j},\qquad
	\bar\alpha_j := \mathbb E_{q(\alpha_j)}[\alpha_j]=\frac{a_{\alpha,j}}{b_{\alpha,j}},\\
	\overline{\ell}_{\alpha,j} := \mathbb E_{q(\alpha_j)}[\log\alpha_j]=\psi(a_{\alpha,j})-\log b_{\alpha,j},\\
	\overline{\ell}_{\pi,j} := \mathbb E_{q(\pi_j)}\bigl[\log\pi_j-\log(1-\pi_j)\bigr] = \psi(a_{\pi,j})-\psi(b_{\pi,j}),
\end{gathered}
\end{equation}
and the partial residual
\begin{equation} \label{eq:residual}
	\mathbf{r}_{-j} = \mathbf{Y}-\sum_{k\ne j}\gamma_k\xi_k\mathbf{x}_k,
\end{equation}
which removes the current mean contributions of all coordinates other than $j$.

\paragraph{Updates.}
In \eqref{eq:elbo-reduced}, the entropy of each of $q(\pi_j)$, $q(\mu_j)$,
and $q(\alpha_j)$ enters with coefficient one, and no other factor depends on
$\pi_j$, $\mu_j$, or $\alpha_j$. The standard coordinate update
\citep{blei2017} therefore applies with $\bar p$ in place of the joint density:
\begin{equation}\label{eq:cavi-bar}
\log q^\star(\theta)
=\mathbb E_{q_{-\theta}}\bigl[\log\bar p(\mathbf Y,\boldsymbol\Theta)\bigr]+\mathrm{const},
\qquad\theta\in\{\pi_j,\mu_j,\alpha_j\}.
\end{equation}
It does not apply to the other two factors: the entropy of
$q(w_j\mid z_j=1)$ enters \eqref{eq:elbo-reduced} with coefficient $\gamma_j$,
and the term $z_j\log q(w_j\mid z_j=1)$ depends on $z_j$. These two factors are
updated by maximizing \eqref{eq:elbo-reduced} directly. We describe the
updates in the order of Algorithm~\ref{alg:cavi}; the derivations are given in
Appendix~\ref{VBI}.

\emph{Active slab.} The part of \eqref{eq:elbo-reduced} that depends on
$q(w_j\mid z_j=1)$ is
\[
\gamma_j\,\mathbb E_{q(w_j\mid z_j=1)}\bigl[K_j(w_j)-\log q(w_j\mid z_j=1)\bigr]
+\mathrm{const},
\]
where
\begin{equation}\label{eq:Kj}
K_j(w_j):=-\frac12\bigl(\|\mathbf x_j\|_2^2+\bar\alpha_j\bigr)w_j^2
+\bigl(\mathbf x_j^\top\mathbf r_{-j}+\bar\alpha_jm_{\mu,j}\bigr)w_j
\end{equation}
collects, up to a constant, the expected log-likelihood and the expected slab
prior log-density given $z_j=1$ and $w_j$. Since $\gamma_j>0$, the maximizer
satisfies $\log q^\star(w_j\mid z_j=1)=K_j(w_j)+\mathrm{const}$, which is the
log-density of the Gaussian distribution with the parameters in step~(b).

\emph{Activation probability.} As a function of $\gamma_j$,
\eqref{eq:elbo-reduced} equals
\begin{equation}\label{eq:gamma-objective}
\gamma_j\bigl(\overline{\ell}_{\pi,j}+\mathcal V_j\bigr)
-\gamma_j\log\gamma_j-(1-\gamma_j)\log(1-\gamma_j)+\mathrm{const},
\end{equation}
where
\[
\begin{aligned}
\mathcal V_j:={}&\mathbb E_Q\bigl[\log p(\mathbf Y\mid\boldsymbol\Theta)
+\log p(w_j\mid\mu_j,\alpha_j)-\log q(w_j\mid z_j=1)\bigm|z_j=1\bigr]\\
&-\mathbb E_Q\bigl[\log p(\mathbf Y\mid\boldsymbol\Theta)\bigm|z_j=0\bigr]
\end{aligned}
\]
is the gain from activating $\beta_j$ and does not depend on $\gamma_j$. The
function \eqref{eq:gamma-objective} is strictly concave, and its maximizer is
$\gamma_j=\{1+\exp(-\zeta_j)\}^{-1}$ with $\zeta_j=\overline{\ell}_{\pi,j}+\mathcal V_j$.
After step~(b), $\mathcal V_j$ simplifies, and $\zeta_j$ takes the form in
step~(c).

\emph{Conjugate factors.} Since $\bar p$ is conjugate in each of $\pi_j$,
$\mu_j$, and $\alpha_j$, the right-hand side of \eqref{eq:cavi-bar} is
\begin{equation}\label{eq:conj-kernels}
\begin{aligned}
\log q^\star(\pi_j)&=(a_\pi^0+\gamma_j-1)\log\pi_j+(b_\pi^0-\gamma_j)\log(1-\pi_j)+\mathrm{const},\\
\log q^\star(\mu_j)&=-\frac{\tau_\mu^0}{2}(\mu_j-m_\mu^0)^2
-\frac{\gamma_j\bar\alpha_j}{2}(\mu_j-\xi_j)^2+\mathrm{const},\\
\log q^\star(\alpha_j)&=\Bigl(a_\alpha^0+\frac{\gamma_j}2-1\Bigr)\log\alpha_j
-\Bigl(b_\alpha^0+\frac{\gamma_j}2\bigl\{\sigma_j^2+(\xi_j-m_{\mu,j})^2+v_{\mu,j}\bigr\}\Bigr)\alpha_j
+\mathrm{const},
\end{aligned}
\end{equation}
the log-densities of the Beta, Normal, and Gamma distributions with the
parameters in steps~(c), (d), and~(e), respectively.

\paragraph{Estimation and selection.}
Given $Q\in\mathcal Q$, we estimate $\boldsymbol\beta_0$ by the variational
posterior mean $\bar{\boldsymbol\beta}=\mathbb E_Q[\boldsymbol\beta]$, with
components $\bar\beta_j=\gamma_j\xi_j$, and select the variables
\[
S_t(\bar{\boldsymbol\beta}):=\{j:|\bar\beta_j|\ge t_n\}
\]
for a deterministic threshold $t_n>0$. The product $\gamma_j\xi_j$ combines the
activation probability with the coefficient magnitude, whereas thresholding
$\gamma_j$ alone uses only the former. Algorithm~\ref{alg:cavi} summarizes the
procedure.

\begin{algorithm}[H]
\caption{CAVI for activation-based VB}
\label{alg:cavi}
\small
\textbf{Input:} $\mathbf Y$, $\mathbf X$, prior hyperparameters,
threshold $t_n>0$, stopping tolerances $\epsilon_{\mathrm{ELBO}},
\epsilon_{\mathrm{mean}}>0$, and a maximum number of sweeps $T_{\max}$.
\begin{enumerate}[leftmargin=1.7em,itemsep=0.25em,topsep=0.25em]
\item Initialize $Q^{(0)}\in\mathcal Q$ with $\gamma_j\in(0,1)$;
compute $\bar{\boldsymbol\beta}^{(0)}$ and
$\operatorname{ELBO}^{(0)}$.
\item For each sweep $t=1,\ldots,T_{\max}$, update coordinates
$j=1,\ldots,d$ in order, using the latest available factors:
\begin{enumerate}[label=(\alph*),leftmargin=1.7em,itemsep=0.1em]
\item Form $\mathbf r_{-j}$ from \eqref{eq:residual}
and evaluate $\bar\alpha_j$, $\overline{\ell}_{\alpha,j}$,
$\overline{\mu_j^2}$, and $\overline{\ell}_{\pi,j}$.
\item Update the active slab:
\[
\sigma_j^2\leftarrow(\|\mathbf x_j\|_2^2+\bar\alpha_j)^{-1},
\qquad
\xi_j\leftarrow \sigma_j^2(\mathbf x_j^\top\mathbf r_{-j}
+\bar\alpha_jm_{\mu,j}).
\]
\item Update the activation probability and Beta factor:
\[
\begin{aligned}
\zeta_j&\leftarrow\overline{\ell}_{\pi,j}+\tfrac12\log \sigma_j^2
+\tfrac12\overline{\ell}_{\alpha,j}+\tfrac{\xi_j^2}{2\sigma_j^2}
-\tfrac12\bar\alpha_j\overline{\mu_j^2},
&\gamma_j&\leftarrow\{1+\exp(-\zeta_j)\}^{-1},\\
a_{\pi,j}&\leftarrow a_\pi^0+\gamma_j,
&b_{\pi,j}&\leftarrow b_\pi^0+1-\gamma_j.
\end{aligned}
\]
\item Update the location factor:
\[
v_{\mu,j}\leftarrow(\tau_\mu^0+\gamma_j\bar\alpha_j)^{-1},
\qquad
m_{\mu,j}\leftarrow v_{\mu,j}
(\tau_\mu^0 m_\mu^0+\gamma_j\bar\alpha_j\xi_j).
\]
\item Update the precision factor:
\[
\begin{aligned}
a_{\alpha,j}&\leftarrow a_\alpha^0+\tfrac12\gamma_j,\quad
b_{\alpha,j}&\leftarrow b_\alpha^0+\tfrac12\gamma_j
\{\sigma_j^2+(\xi_j-m_{\mu,j})^2+v_{\mu,j}\}.
\end{aligned}
\]
\end{enumerate}
\item After each complete sweep, compute
$\bar{\boldsymbol\beta}^{(t)}$ and $\operatorname{ELBO}^{(t)}$.
Stop if both conditions
\[
\frac{|\operatorname{ELBO}^{(t)}-\operatorname{ELBO}^{(t-1)}|}
{1+|\operatorname{ELBO}^{(t-1)}|}
<\epsilon_{\mathrm{ELBO}},
\qquad
\|\bar{\boldsymbol\beta}^{(t)}-
\bar{\boldsymbol\beta}^{(t-1)}\|_\infty<\epsilon_{\mathrm{mean}}
\]
hold for two consecutive sweeps, or the sweep limit is reached.
\end{enumerate}
\textbf{Output:} $\bar\beta_j=\gamma_j\xi_j$,
$S_t(\bar{\boldsymbol\beta})$, and the termination reason.
\end{algorithm}

Let $\widetilde Q\in\mathcal Q$ denote the distribution returned by
Algorithm~\ref{alg:cavi}. Its variational parameters, and hence $\widetilde Q$,
$\bar{\boldsymbol\beta}=\mathbb E_{\widetilde Q}[\boldsymbol\beta]$, and
$S_t(\bar{\boldsymbol\beta})$, depend on $\mathbf Y$; we use $\widetilde Q$
also for the induced distribution of $\boldsymbol\beta$. The ELBO is not
jointly concave in the variational parameters, so coordinate ascent need not
reach a global maximum. We measure the accuracy of the computed solution as
follows.

\begin{definition}[Optimization gap]\label{def:optimization}
The optimization gap of the computed distribution $\widetilde Q$, whose
variational parameters are measurable functions of $\mathbf Y$, is
\[
\Delta_{\rm opt}(\mathbf{Y})
:= \sup_{Q\in\mathcal{Q}}\operatorname{ELBO}(Q) - \operatorname{ELBO}(\widetilde Q)\ge0.
\]
\end{definition}

The supremum need not be attained, and $\Delta_{\rm opt}=0$ for a global
maximizer of the ELBO.

\subsection{Main Results}\label{sec:theory}

The results of this subsection concern model~\eqref{eq-model} in the regime
\eqref{eq-sparse}. Besides
Assumptions~\ref{ass:inclusion} and~\ref{ass:slab} on the prior, they require a
condition on the design matrix, which involves the following constants. Let
\begin{equation}\label{eq:Coracle}
C_{4}:=\kappa+2+\log C_{1}+\frac12\left\{C_{2}\tau_\mu^0
+\bigl|\log b_\alpha^0-\psi(a_\alpha^0)\bigr|
+\log(1+\bar\alpha)+\frac{\bar\alpha}{\tau_\mu^0}\right\},
\end{equation}
where $\bar\alpha=a_\alpha^0/b_\alpha^0$ is the prior mean of $\alpha_j$, so that
$C_4$ depends only on $\kappa$, $C_{1}$, $C_{2}$, and the slab hyperparameters
$a_\alpha^0$, $b_\alpha^0$, and $\tau_\mu^0$. For a constant
$C_{\rm opt}\ge0$, the tolerance on the optimization gap, set
\begin{equation}\label{eq:constants}
L_\star:=1+\frac{4\,(1+C_{1}+C_{4}+C_{\rm opt})}{\kappa-1},
\end{equation}
which depends only on $\kappa$, $C_{1}$, $C_{2}$, $C_{\rm opt}$, and the slab
hyperparameters, and not on the design matrix.

\begin{assumption}[Design]\label{ass:design}
There exists a constant $C_{3}>0$, independent of $n$, $d$, and $s_0$, such
that $\sigma_{\mathbf X,L_\star}(s_n):=\sigma_{\min}\bigl(\mathbf X;\lfloor L_\star s_n\rfloor+s_n\bigr)\ge C_{3}$ for all sufficiently large $d$.
\end{assumption}

\begin{remark}\label{rem:design}
Under \eqref{eq:normalization}, $\sigma_{\min}(\mathbf X;k)$ is the smallest
scaled sparse singular value of \citet{castillo2015}, and conditions of this
type are closely related to the sparse Riesz condition \citep{zhang2008} and
the restricted eigenvalue condition \citep{bickel2009}.
Since $\sigma_{\min}(\mathbf X;k)$ is nonincreasing in $k$,
Assumption~\ref{ass:design} gives
$C_{3}\le\sigma_{\mathbf X,L_\star}(s_0)\le1$ for every $1\le s_0\le s_n$.
The multiple $L_\star$ is needed because $\lfloor L_\star s_0\rfloor$ has to
bound the number of coordinates activated by the variational posterior: then
$\boldsymbol\beta-\boldsymbol\beta_0$ has at most $\lfloor L_\star s_0\rfloor+s_0$
nonzero entries, and
$\|\mathbf X(\boldsymbol\beta-\boldsymbol\beta_0)\|_2
\ge C_{3}\sqrt n\,\|\boldsymbol\beta-\boldsymbol\beta_0\|_2$.
\end{remark}

Finally, set
\begin{equation}\label{eq:Mstar}
M_\star:=\left\{\frac{32\,(L_\star+1)}{C_{3}^2}
+8\,(C_{4}+C_{\rm opt})\right\}^{1/2},
\end{equation}
which depends in addition on $C_{3}$, and define the radius and the event
\begin{equation}\label{eq:rn}
r_n:=\frac{\sqrt{s_0\log d}}{\sigma_{\mathbf X,L_\star}(s_0)\sqrt n},
\qquad
\mathcal A_n:=\bigl\{\Delta_{\rm opt}(\mathbf Y)\le C_{\rm opt}\,s_0\log d\bigr\}.
\end{equation}

\begin{theorem}[Concentration and estimation]\label{thm:main}
Suppose that Assumptions~\ref{ass:inclusion}--\ref{ass:design} hold. Then, for all
sufficiently large $d$,
\begin{equation}\label{eq:main-second-moment}
\mathbb P_{\boldsymbol\beta_0}\Bigl(
\mathbb E_{\widetilde Q}\bigl[\|\boldsymbol\beta-\boldsymbol\beta_0\|_2^2\bigr]
>M_\star^2r_n^2,\ \mathcal A_n\Bigr)
\le\frac3d.
\end{equation}
Consequently, on $\mathcal A_n$ and outside an event of probability at most
$3/d$:
\begin{enumerate}[label=\textup{(\alph*)},leftmargin=2em]
\item the variational posterior satisfies
$\widetilde Q\bigl(\|\boldsymbol\beta-\boldsymbol\beta_0\|_2>Mr_n\bigr)
\le M_\star^2/M^2$ for every $M>0$;
\item the variational posterior mean satisfies
$\|\bar{\boldsymbol\beta}-\boldsymbol\beta_0\|_2\le M_\star r_n$.
\end{enumerate}
\end{theorem}

Parts~(a) and~(b) follow from \eqref{eq:main-second-moment} by Markov's
inequality under $\widetilde Q$ and by Jensen's inequality, respectively.
Part~(a) is informative for $M>M_\star$.

\begin{remark}[Optimization gap]\label{rem:optimization}
Theorem~\ref{thm:main} makes no assumption on the algorithm. The event
$\mathcal A_n$ states that the ELBO of the computed distribution is within
$C_{\rm opt}s_0\log d$ of the supremum; the scale $s_0\log d$ is that of the
oracle bound in Lemma~\ref{lem:oracle} in the Appendix. For a
global maximizer of the ELBO, $\mathcal A_n$ holds with $C_{\rm opt}=0$ for
every $\mathbf Y$, and the bounds are unconditional. In general,
\[
\mathbb P_{\boldsymbol\beta_0}\bigl(
\|\bar{\boldsymbol\beta}-\boldsymbol\beta_0\|_2>M_\star r_n\bigr)
\le\frac3d+\mathbb P_{\boldsymbol\beta_0}(\mathcal A_n^c),
\]
and a larger tolerance $C_{\rm opt}$ enlarges $\mathcal A_n$ at the price of
larger constants $L_\star$ and $M_\star$. The proof uses $\mathcal A_n$ only
through the inequality
$\operatorname{ELBO}(\widetilde Q)\ge
\operatorname{ELBO}(Q^\star)-C_{\rm opt}s_0\log d$, where
$Q^\star\in\mathcal Q$ is an oracle distribution centered at
$\boldsymbol\beta_0$.
\end{remark}

\begin{remark}[Rate]\label{rem:radius}
By Remark~\ref{rem:design}, $r_n$ is of order $\sqrt{s_0\log d/n}$ and
$r_n\le C_{3}^{-1}\sqrt{s_n\log d/n}$ uniformly in $\boldsymbol\beta_0$, so
the bounds are informative when the sparsity-to-sample-size ratio is small. The
radius has the form of the contraction rate of point-mass spike-and-slab
posteriors in \citet{castillo2015} and matches the minimax rate over $s_0$-sparse vectors up
to the replacement of $\log(d/s_0)$ by $\log d$ \citep{raskutti2011}. The
global minimizer of the KL divergence attains a rate of the same order
\citep{rayszabo2022}.
\end{remark}

The proof of Theorem~\ref{thm:main} is given in Appendix~\ref{app:proofs}. It compares the ELBO of $\widetilde Q$ with that of the
oracle $Q^\star$, for which
$\frac12\mathbb E_{Q^\star}\|\mathbf X(\boldsymbol\beta-\boldsymbol\beta_0)\|_2^2
+\operatorname{KL}(Q^\star\parallel\Pi)\le C_{4}s_0\log d$
(Lemma~\ref{lem:oracle}). On $\mathcal A_n$, this bounds the expected
prediction error under $\widetilde Q$ by a noise term plus a multiple of
$s_0\log d$. A change-of-measure argument shows that, outside an event of probability at
most $d^{-s_0}$, the expected model size under $\widetilde Q$ is at most
$(L_\star-1)s_0/2$ on $\mathcal A_n$ (Lemma~\ref{lem:model-size}), so that
Assumption~\ref{ass:design}
converts the prediction error into the second-moment bound in
\eqref{eq:main-second-moment}.

We now turn to variable selection. For a selected set $S$, let
\begin{equation}\label{eq:f1}
F_1(S,S_0):=\frac{2|S\cap S_0|}{|S|+s_0}
=\frac{2\TP}{2\TP+\FP+\FN}
\end{equation}
denote the $F_1$-score, or Dice coefficient \citep{dice1945}, where $\TP$,
$\FP$, and $\FN$ are the numbers of true positives, false positives, and false
negatives; $F_1(S,S_0)=1$ if and only if $S=S_0$.

\begin{theorem}[Support recovery]\label{thm:support}
Under the conditions of Theorem~\ref{thm:main}, let the threshold $t_n>0$ and
the lower bound $\beta_{\min}>t_n$ be deterministic. For all sufficiently large
$d$ and every $\boldsymbol\beta_0$ with
$\min_{j\in S_0}|\beta_{0,j}|\ge\beta_{\min}$,
\[
\mathbb P_{\boldsymbol\beta_0}\left(
F_1(S_t(\bar{\boldsymbol\beta}),S_0)
<1-\frac{M_\star^2\log d}
{n\,\sigma_{\mathbf X,L_\star}(s_0)^2
\min\{t_n,\beta_{\min}-t_n\}^2},\ \mathcal A_n\right)
\le\frac3d.
\]
\end{theorem}

Theorem~\ref{thm:support} follows from Theorem~\ref{thm:main}(b) and a
deterministic inequality: every false positive forces an error of at least
$t_n$ in the corresponding coordinate of $\bar{\boldsymbol\beta}$, and every
false negative an error of at least $\beta_{\min}-t_n$
(Proposition~\ref{lem:selection-error} in the Appendix). Since
$1-F_1(S,S_0)\le(\FP+\FN)/s_0$, Theorem~\ref{thm:support} bounds the Hamming
distance between $S_t(\bar{\boldsymbol\beta})$ and $S_0$ relative to $s_0$;
minimax rates for variable selection under Hamming loss are given by
\citet{butucea2018}, and thresholding of Lasso estimates is analyzed by
\citet{zhou2009}. Since
$\sigma_{\mathbf X,L_\star}(s_0)\ge C_{3}$, the choice $t_n=\beta_{\min}/2$ gives, on
$\mathcal A_n$ and with probability at least $1-3/d$,
\begin{equation}\label{eq:threshold}
F_1(S_t(\bar{\boldsymbol\beta}),S_0)
\ge1-\frac{M_\star^2}{C_{3}^2\,\mathrm{SNR}^2},
\qquad
\mathrm{SNR}:=\frac{\beta_{\min}}{2\sqrt{\log d/n}}.
\end{equation}

\begin{remark}[Noise level]\label{rem:snr}
The quantity $2\sqrt{\log d/n}$ in \eqref{eq:threshold} is the noise level of
the problem. If $\|\mathbf x_j\|_2=\sqrt n$, then
$\mathbf x_j^\top\mathbf Y/n=\beta_{0,j}
+\sum_{k\ne j}(\mathbf x_j^\top\mathbf x_k/n)\beta_{0,k}
+\mathbf x_j^\top\boldsymbol\varepsilon/n$, and
$\max_j|\mathbf x_j^\top\boldsymbol\varepsilon|/n\le2\sqrt{\log d/n}$ with
probability at least $1-2/d$ (Lemma~\ref{lem:noise} in the Appendix). The $F_1$-score is therefore close to one when the smallest signal
is large compared with the noise that affects all $d$ predictors
simultaneously.
\end{remark}

\begin{remark}[Role of Assumption~\ref{ass:inclusion}]\label{rem:role-inclusion}
A heuristic computation explains why Theorems~\ref{thm:main}
and~\ref{thm:support} require the prior calibration of
Assumption~\ref{ass:inclusion}. The activation log-odds of coordinate $j$ in
Algorithm~\ref{alg:cavi} is
\[
\zeta_j=\underbrace{\overline{\ell}_{\pi,j}}_{\text{prior log-odds}}
+\underbrace{\tfrac12\bigl(\log \sigma_j^2+\overline{\ell}_{\alpha,j}\bigr)}_{\text{complexity penalty}}
+\underbrace{\frac{\xi_j^2}{2\sigma_j^2}}_{\text{data-fit gain}}
\underbrace{-\tfrac12\bar\alpha_j\overline{\mu_j^2}}_{\text{slab-center penalty}},
\]
with $\sigma_j^2=(\|\mathbf x_j\|_2^2+\bar\alpha_j)^{-1}$ from step~(b).
Consider $j\notin S_0$ with $\|\mathbf x_j\|_2^2=n$ near a solution that has
fitted the true signal, so that the partial residual is approximately the noise
$\boldsymbol\varepsilon$. Then $\sigma_j^2=(n+\bar\alpha_j)^{-1}\approx n^{-1}$,
so $\frac12\log \sigma_j^2\approx-\frac12\log n$. By step~(b), the data-fit gain
equals $\frac12\sigma_j^2(\mathbf x_j^\top\mathbf r_{-j}+\bar\alpha_jm_{\mu,j})^2$;
since $\mathbf r_{-j}\approx\boldsymbol\varepsilon$ and the term
$\bar\alpha_jm_{\mu,j}=\mathcal O(1)$ is negligible compared with
$\mathbf x_j^\top\boldsymbol\varepsilon$, which is of order $\sqrt n$, the
data-fit gain is approximately $(\mathbf x_j^\top\boldsymbol\varepsilon)^2/(2n)$.
Since $\psi(x)=\log x+\mathcal O(1)$ for $x\ge1$, the prior log-odds equals
$\log\{\eta/(1-\eta)\}+\mathcal O(1)$ when $a_\pi^0\ge1$. Finally,
$\frac12\overline{\ell}_{\alpha,j}-\frac12\bar\alpha_j\overline{\mu_j^2}$ is close
to the constant
$c=\frac12\{\psi(a_\alpha^0)-\log b_\alpha^0\}-\frac12\bar\alpha\{(m_\mu^0)^2+(\tau_\mu^0)^{-1}\}$.
Since $\mathbf x_j^\top\boldsymbol\varepsilon/\sqrt n\sim\mathcal N(0,1)$, to
first order the maximum of $(\mathbf x_j^\top\boldsymbol\varepsilon)^2/n$
over the $d-s_0$ irrelevant coordinates is $2\log d$, so the irrelevant
coordinate most likely to be activated has
\[
\zeta_{\max}\approx
\underbrace{\log d-\tfrac12\log n}_{\text{multiplicity}}
+\underbrace{\log\frac{\eta}{1-\eta}}_{\text{prior log-odds}}+c,
\]
and no irrelevant coordinate is activated once $\zeta_{\max}$ is clearly
negative. When $d\ge n\to\infty$, the multiplicity term is at least
$\frac12\log n\to\infty$, and only the prior can compensate: this requires
$\eta\lesssim d^{-1}$, and Assumption~\ref{ass:inclusion} takes
$\eta\asymp d^{-\kappa}$ with $\kappa>1$, the additional $(\kappa-1)\log d$
controlling the number of candidate supports; see \citet{scott2010} for the
multiplicity correction provided by such priors.
\end{remark}

\section{Numerical Experiments}
\label{sec:experiments}

In this section, we assess the effectiveness of activation-based VB in support recovery and coefficient estimation, using the VB method of \citet{rayszabo2022} and two cross-validated Lasso procedures as benchmarks. The experiments vary sample size, signal strength, sparsity, and correlation among the columns of the design matrix one at a time, and then examine computing time and the role of the prior calibration. We first describe the data generation process for our simulation studies and specify the initialization schemes for each evaluated algorithm. 

Specifically, in each replication, we generate $\mathbf Y$ from
\eqref{eq-model} with $\boldsymbol\beta=\boldsymbol\beta_0$, where the noise vector $\boldsymbol\varepsilon$ is independent of the design matrix and the coefficients. The design matrix $\mathbf X$ is obtained from a raw matrix $\widetilde{\mathbf X}$ with independent rows generated as
\[
\widetilde{\mathbf X}_{i\cdot}\overset{\mathrm{iid}}{\sim}
\mathcal N(\mathbf0,\boldsymbol\Sigma_\rho),\qquad
(\boldsymbol\Sigma_\rho)_{jk}=\rho^{|j-k|},
\quad i=1,\ldots,n,\quad 0\le\rho<1.
\]
This Toeplitz covariance structure corresponds to an autoregressive model of order 1 (AR(1)), where $\rho$ governs the correlation decay among the columns of $\widetilde{\mathbf X}$.
Centering and scaling each column of $\widetilde{\mathbf X}$ to Euclidean norm
$\sqrt n$ gives $\mathbf X$, which satisfies the normalization \eqref{eq:normalization}.
The true coefficient vector $\boldsymbol\beta_0$ is generated by selecting its support $S_0$ uniformly among all subsets of $\{1, \ldots, d\}$ of size $s_0$, with all other coordinates set to zero. We draw $\tilde{s}$ uniformly from $\{1,\ldots,s_0\}$ and randomly select
$\tilde{s}$ coordinates in $S_0$ to have magnitude $\beta_{\min}>0$.
The remaining active magnitudes are drawn independently from
$\operatorname{Unif}(\beta_{\min},4\beta_{\min})$.
Each active coefficient is independently assigned a positive or
negative sign with equal probability, so that
$\min_{j\in S_0}|\beta_{0,j}|=\beta_{\min}$.

After generating the datasets as described above, we run the proposed activation-based VB method and the three competing methods below on each dataset. The activation-based VB method is implemented using Algorithm~\ref{alg:cavi} with the following prior hyperparameter configuration: $a_\pi^0=1$, $b_\pi^0=d^{1.05}-1$, $a_\alpha^0=b_\alpha^0=2$, $m_\mu^0=0$, and $\tau_\mu^0=1$. Consequently, the prior activation probability is $\eta=d^{-1.05}$. For the variational parameters, we initialize the activation probabilities to this prior mean ($\gamma_j = d^{-1.05}$), along with the active-slab means $\xi_j=0$ and variances $\sigma_j^2=(n+1)^{-1}$. All remaining variational factors are initialized to match their respective prior distributions, and the coordinate updates are performed sequentially in their natural numerical order. Each dataset receives one main run with
$\epsilon_{\mathrm{ELBO}}=10^{-8}$,
$\epsilon_{\mathrm{mean}}=10^{-6}$, and $T_{\max}=1000$.
As a diagnostic only, a second run starts at the true support, with
$\gamma_j=1-10^{-6}$ and $\xi_j$ the least-squares coefficient on $S_0$ for
$j\in S_0$; its ELBO counts as larger if it exceeds that of the main run
by more than $10^{-6}(1+|\operatorname{ELBO}|)$.
The estimated support is $\{j:|\gamma_j\xi_j|\ge t_n\}$ with
$t_n=\sqrt{\log d/n}$. 
This threshold is half the noise level $2\sqrt{\log d/n}$ of
Remark~\ref{rem:snr}; Theorem~\ref{thm:support} allows any
$t_n<\beta_{\min}$ and does not single out a value. The choice matters
little here: the rule $\gamma_j>1/2$ selects the same support in at least
$94\%$ of replications in every setting.

For comparison, the Lasso estimator \citep{tibshirani1996} is
\[
\widehat{\boldsymbol\beta}^{\mathrm L}(\lambda)
\in\operatorname*{arg\,min}_{\boldsymbol\beta\in\mathbb R^d}
\left\{\frac{\|\mathbf Y-\mathbf X\boldsymbol\beta\|_2^2}{2n}
+\lambda\|\boldsymbol\beta\|_1\right\}.
\]
The regularization parameter $\lambda$ is selected by tenfold
cross-validation (CV) over $100$ logarithmically spaced values in
$[0.01\lambda_{\max},\lambda_{\max}]$, where
$\lambda_{\max}=\|\mathbf X^\top\mathbf Y\|_\infty/n$.
Let $\mathrm{CV}(\lambda)$ denote the mean validation squared error
across the ten folds, and let $\mathrm{SE}(\lambda)$ be the sample
standard deviation of the fold errors divided by $\sqrt{10}$.
We consider two selection rules:
\[
\lambda_{\min}
\in\operatorname*{arg\,min}_{\lambda}\mathrm{CV}(\lambda),
\qquad
\lambda_{\mathrm{1se}}
=\max\left\{\lambda:
\mathrm{CV}(\lambda)\le
\mathrm{CV}(\lambda_{\min})+\mathrm{SE}(\lambda_{\min})
\right\},
\]
where both optimizations are over the candidate grid, with ties
in the first rule resolved by choosing the largest $\lambda$.
The first rule minimizes the CV error, while the
second selects the largest penalty within one standard error
of the minimum.
For each replication, both estimators are refitted on the full
dataset at their selected penalties, and their nonzero coefficients
define the estimated supports.
We refer to these procedures as Lasso-CV ($\lambda_{\min}$) and
Lasso-CV ($\lambda_{\mathrm{1se}}$). We fit Lasso using the coordinate-descent solver in scikit-learn $1.8$, setting the solver tolerance to $10^{-6}$ during CV
and $10^{-10}$ when refitting on the full dataset at the selected penalties.

We also run the mean-field VB of \citet{rayszabo2022}, denoted RS-VB, with
the settings of their simulations (standard Laplace slab, prior activation
probability $1/(d+1)$, ridge initialization, entropy tolerance $10^{-5}$),
except that, to compare priors rather than update orders, its coordinates are
updated in natural order as for activation-based VB. It selects
$\{j:\gamma_j>1/2\}$ for its activation probabilities $\gamma_j$. Its slab
updates have no closed form; we use safeguarded Newton steps, which on all
timed datasets give the same supports as the Brent search of the authors' R code.

Each setting has $500$ independent replications, with all methods fitted to the same data within each replication.
For each replication $r$, we compute TP, FP, FN, and $F_1$ for the
estimated support $\widehat S^{(r)}$ and the true support $S_0^{(r)}$.
We also record the exact-recovery indicator
$E^{(r)}=\mathbbm{1}\{\widehat S^{(r)}=S_0^{(r)}\}$ and the estimation
error $\|\widehat{\boldsymbol\beta}^{(r)}-\boldsymbol\beta_0^{(r)}\|_2$,
where $\widehat{\boldsymbol\beta}$ is the variational posterior mean for
activation-based VB and RS-VB and the refitted Lasso estimate for Lasso-CV. The error figures add two references: least squares on the
true support (oracle) and the zero estimate
$\widehat{\boldsymbol\beta}=\mathbf0$. Except for computing time, every table entry has the form
mean $\pm$ SD, computed over the $500$ replications. For each metric $T$ among TP, FP, FN, $F_1$,
$E$, and the estimation error, write $T^{(r)}$ for its value in replication
$r$. The reported mean and sample standard deviation (SD) are
\[
\overline T=\frac{1}{500}\sum_{r=1}^{500}T^{(r)},
\qquad
\operatorname{SD}(T)=\Biggl\{\frac{1}{499}\sum_{r=1}^{500}
\bigl(T^{(r)}-\overline T\bigr)^2\Biggr\}^{1/2}.
\]
The mean of $E^{(r)}$ is the exact-recovery rate. The SD describes
the spread of a metric across replications, not the uncertainty of
$\overline T$. Because the metrics are bounded and often skewed,
$\overline T\pm\operatorname{SD}(T)$ can fall outside the attainable range
of $T$. Comparisons between two methods are paired: we take the difference
of a metric within each replication and report its mean $\pm$ SD, together
with the proportion of replications in which each method is better.
In the figures, each point is a mean and each bar extends one SD
on either side of it; a bar that reaches the bottom of a logarithmic axis
is truncated there. Runtime is measured in a separate single-threaded
benchmark on the first ten replications of each setting, and we report
only its mean over these ten values.

All tables of this section, including the numerical values underlying the
figures, are given in Appendix~\ref{app:tables}.

\begin{figure}[H]
\centering
\includegraphics[width=\linewidth,height=0.82\textheight,keepaspectratio]{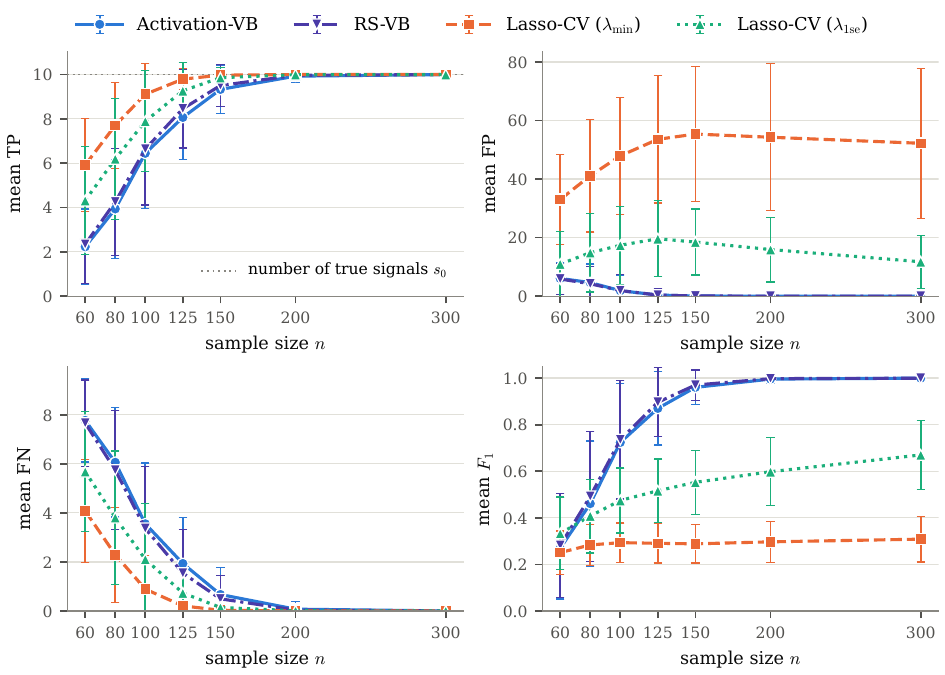}
\caption{Support recovery for different sample sizes (mean $\pm$ SD).}
\label{fig:sweep_n}
\end{figure}

\begin{figure}[H]
\centering
\includegraphics[width=0.667\linewidth,height=0.82\textheight,keepaspectratio]{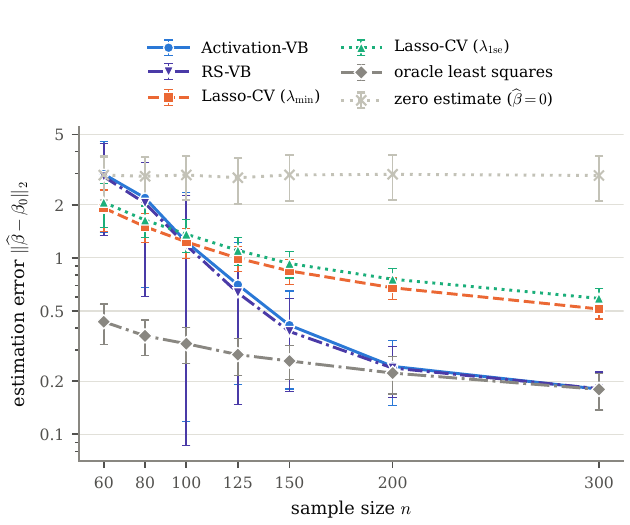}
\caption{Estimation error as the sample size $n$ varies (mean $\pm$ SD).}
\label{fig:error_n}
\end{figure}

\paragraph{Effect of sample size.}
We vary $n$ over $\{60,80,100,125,150,200,300\}$ while fixing
$(d,s_0,\beta_{\min},\rho)=\allowbreak(1000,10,0.5,0)$.
Table~\ref{tab:sample-size} and Figure~\ref{fig:sweep_n} report TP, FP, FN, and $F_1$-score for the four methods, and Figure~\ref{fig:error_n} the estimation error.

From Table~\ref{tab:sample-size}, we find that activation-based VB improves substantially as the sample size increases. Specifically, its mean number of true positives rises from $2.23$ at $n=60$ to $9.93$ at $n=200$, while its mean number of false positives is at most $0.04$ for $n\geq150$. At $n=300$, it recovers the support exactly in $99.4\%$ of replications. The corresponding mean estimation error is $0.180$, matching the oracle least-squares error to three decimal places, compared with $0.513$ and $0.589$ for the two Lasso procedures. Lasso detects more signals when observations are scarce, but also includes more inactive variables. At $n=200$, its mean false-positive counts are $54.27$ and $15.92$ under $\lambda_{\min}$ and $\lambda_{\mathrm{1se}}$, respectively, compared with $0.01$ for activation-based VB. Against the Lasso, activation-based VB has the higher mean $F_1$ for $n\geq80$, but the smaller mean estimation error only for $n\geq125$. At $n=100$ it ties with Lasso-CV ($\lambda_{\min}$), $1.230$ versus $1.231$, and for $n\leq80$, where $s_0\log d/n\geq0.86$, both Lasso procedures are more accurate, with $1.502$ and $1.637$ versus $2.186$ at $n=80$. At $n=60$, outside the regime \eqref{eq-sparse} since $s_0\log d\approx69>n$, Lasso-CV ($\lambda_{\mathrm{1se}}$) also has the higher mean $F_1$, $0.333$ versus $0.269$. RS-VB is close to activation-based VB at every $n$: their mean $F_1$-scores differ by at most $0.031$ and their mean estimation errors by at most $0.144$.

\begin{figure}[H]
\centering
\includegraphics[width=\linewidth,height=0.82\textheight,keepaspectratio]{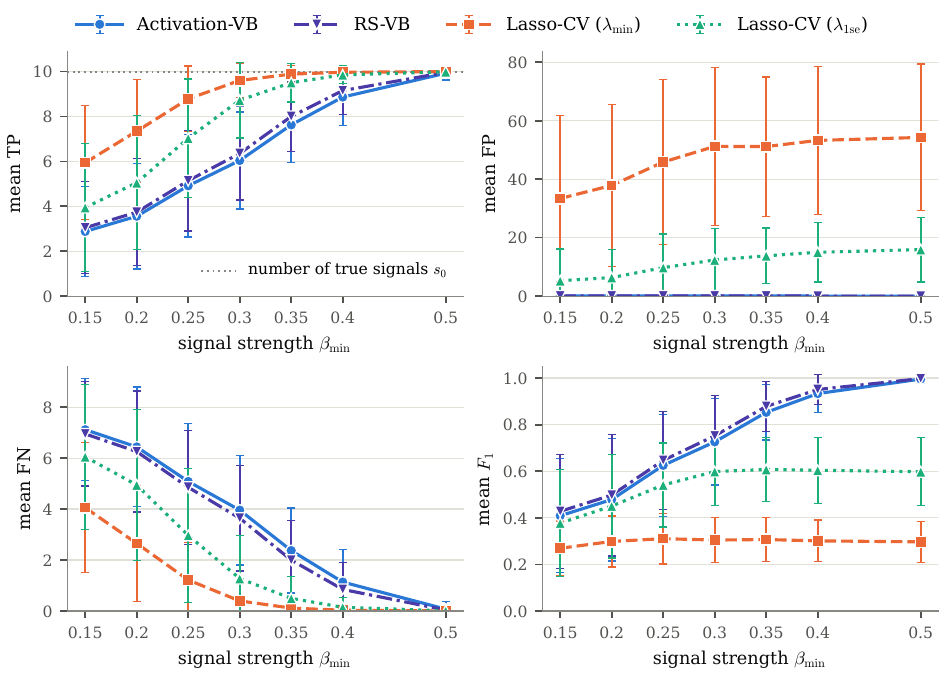}
\caption{Support recovery for different $\beta_{\min}$ (mean $\pm$ SD).}
\label{fig:sweep_beta_min}
\end{figure}

\begin{figure}[H]
\centering
\includegraphics[width=0.667\linewidth,height=0.82\textheight,keepaspectratio]{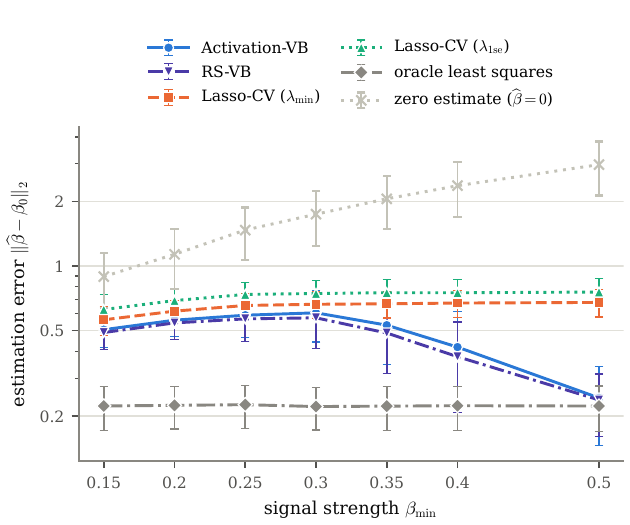}
\caption{Estimation error as $\beta_{\min}$ varies (mean $\pm$ SD).}
\label{fig:error_beta_min}
\end{figure}

\paragraph{Effect of signal strength.}
We vary
$\beta_{\min}\in\{0.15,\allowbreak 0.20,\allowbreak 0.25,\allowbreak 0.30,\allowbreak 0.35,\allowbreak 0.40,\allowbreak 0.50\}$
while fixing $(n,d,s_0,\rho)=(200,1000,10,0)$. Table~\ref{tab:signal} and Figure~\ref{fig:sweep_beta_min} report the support recovery, and Figure~\ref{fig:error_beta_min} the estimation error.

As shown in Table~\ref{tab:signal}, activation-based VB maintains a mean false-positive count of at most $0.08$ throughout. As $\beta_{\min}$ increases from $0.15$ to $0.50$, its mean true-positive count rises from $2.88$ to $9.93$ and its mean $F_1$ from $0.409$ to $0.996$. At $\beta_{\min}=0.15$, Lasso-CV ($\lambda_{\min}$) detects
$5.94$ signals on average but selects $33.39$ inactive variables, compared with $2.88$ and $0.03$ for activation-based VB.
At every signal strength, activation-based VB has a higher mean $F_1$ and a
smaller mean estimation error than both Lasso procedures, although many weak
signals remain undetected. RS-VB is close, with a mean $F_1$ higher by at most $0.026$.
The true-support initialization produces nearly identical
selection results in this experiment, suggesting that the
missed signals are not primarily attributable to initialization.
They reflect the signal strength instead: for $\beta_{\min}\le0.35$ the smallest coefficients lie below the noise level $2\sqrt{\log d/n}\approx0.372$ of Remark~\ref{rem:snr}, and at $\beta_{\min}=0.15$ they lie below the threshold $t_n\approx0.186$, so the condition $\beta_{\min}>t_n$ of Theorem~\ref{thm:support} fails.

\begin{figure}[H]
\centering
\includegraphics[width=\linewidth,height=0.82\textheight,keepaspectratio]{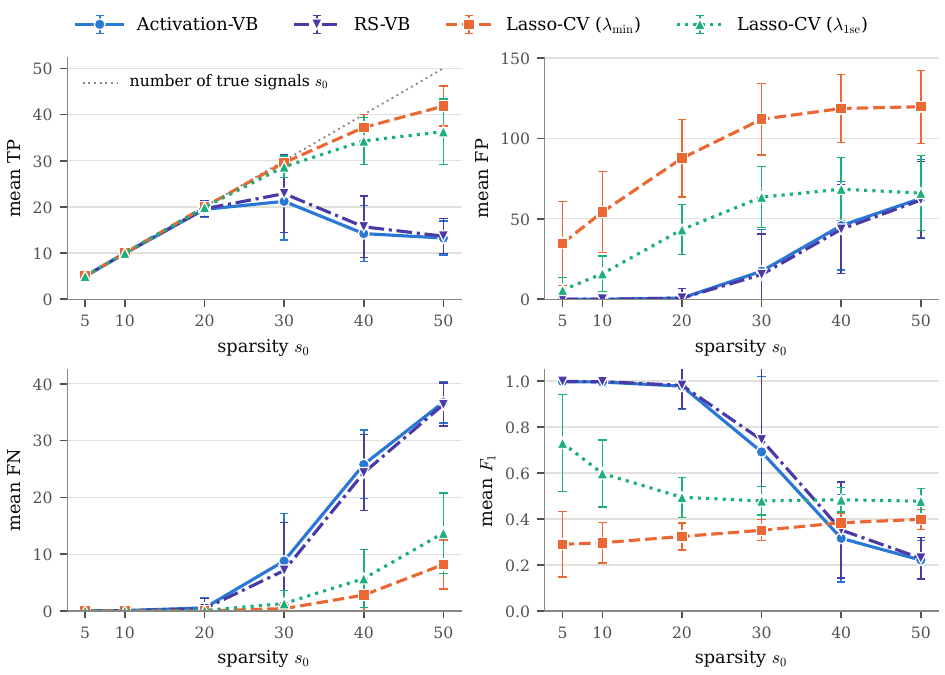}
\caption{Support recovery for different $s_0$ (mean $\pm$ SD).}
\label{fig:sweep_s0}
\end{figure}

\begin{figure}[H]
\centering
\includegraphics[width=0.667\linewidth,height=0.82\textheight,keepaspectratio]{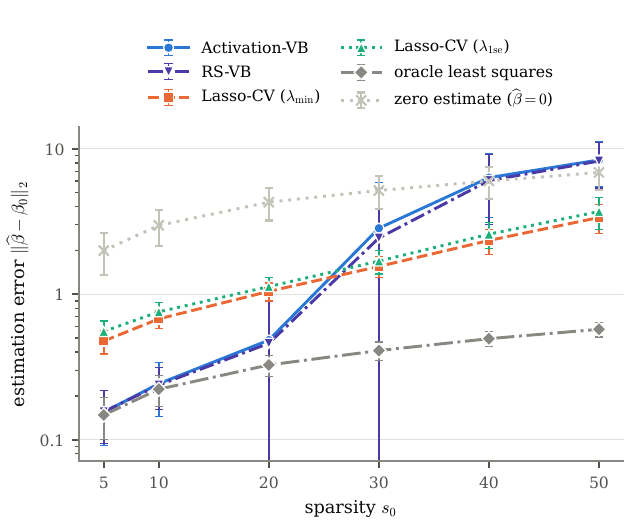}
\caption{Estimation error as $s_0$ varies (mean $\pm$ SD).}
\label{fig:error_s0}
\end{figure}

\paragraph{Effect of sparsity.}
We vary $s_0 \in \{5, 10, 20, 30, 40, 50\}$ while fixing $(n,d,\beta_{\min},\rho)=(200,1000,0.5,0)$. The results are presented in Table~\ref{tab:sparsity} and Figures~\ref{fig:sweep_s0} and~\ref{fig:error_s0}.

As summarized in Table~\ref{tab:sparsity}, activation-based VB achieves a mean $F_1$-score between $0.978$ and $0.998$ for $s_0 \le 20$, but its performance deteriorates as the true support becomes denser; for $s_0\ge30$, $s_0\log d>n$, so these settings lie outside the regime \eqref{eq-sparse} covered by our theory. For instance, at $s_0=50$, it detects only $13.26$ true signals on average while selecting $62.69$ inactive variables. Activation-based VB has a higher mean $F_1$-score than both Lasso procedures at $s_0=30$, where its $F_1$-score exceeds $0.9$ in $45.6\%$ of replications but falls below $0.5$ in $32.6\%$, and a lower one than Lasso-CV ($\lambda_{\mathrm{1se}}$) at $s_0=40$ and $s_0=50$. RS-VB deteriorates in the same way, with mean $F_1$-scores $0.744$, $0.352$, and $0.229$ at $s_0=30$, $40$, and $50$. Regarding coefficient estimation, both VB methods fall behind the Lasso procedures for $s_0 \ge 30$. At $s_0=50$, the mean estimation errors of activation-based VB and Lasso-CV ($\lambda_{\min}$) are $8.382$ and $3.370$, and the former exceeds the $6.873$ of the zero estimate. Initialization plays a substantial role in these denser settings: starting activation-based VB at the true support reduces the mean false-negative count from $36.74$ to $2.56$, against $36.34$ for RS-VB, and yields a larger ELBO in $98.4\%$ of the replications. These diagnostics indicate a large optimization gap, which contributes substantially to the performance deterioration observed for dense supports.

\begin{figure}[htbp]
\centering
\includegraphics[width=\linewidth,height=0.82\textheight,keepaspectratio]{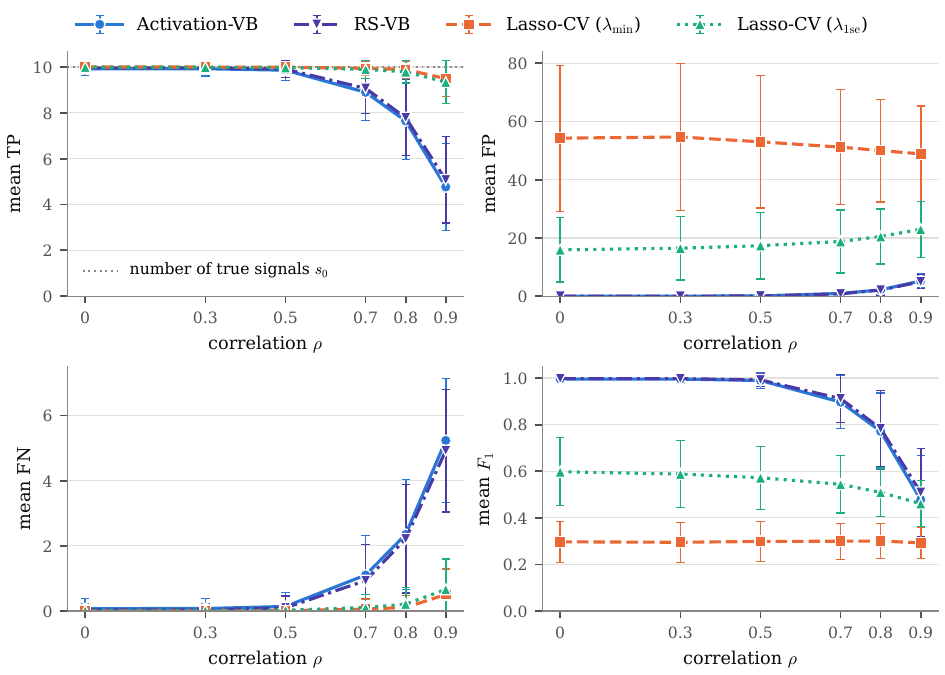}
\caption{Support recovery for different $\rho$ (mean $\pm$ SD).}
\label{fig:sweep_rho}
\end{figure}

\begin{figure}[htbp]
\centering
\includegraphics[width=0.667\linewidth,height=0.82\textheight,keepaspectratio]{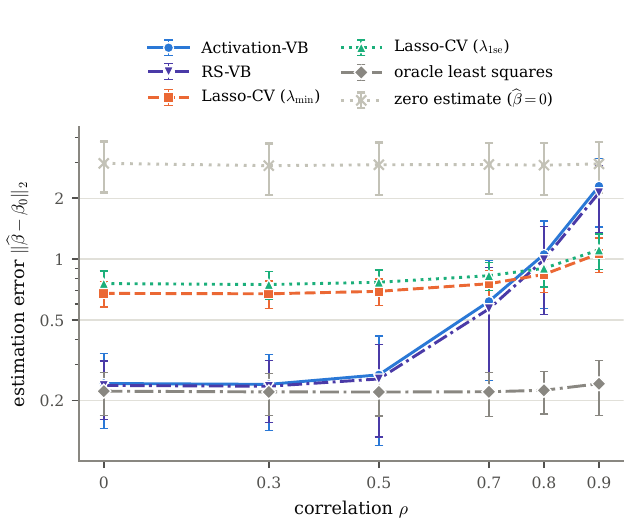}
\caption{Estimation error as the correlation $\rho$ varies (mean $\pm$ SD).}
\label{fig:error_rho}
\end{figure}

\paragraph{Effect of correlation.}
We vary the correlation among the columns of $\mathbf X$ through the AR(1) parameter $\rho \in \{0, 0.3, 0.5, 0.7, 0.8, 0.9\}$, while fixing the other factors at $(n, d, s_0, \beta_{\min}) = (200, 1000, 10, 0.5)$. Table~\ref{tab:correlation} and Figure~\ref{fig:sweep_rho} show the resulting changes in support recovery, and Figure~\ref{fig:error_rho} the estimation error.

As detailed in Table~\ref{tab:correlation}, activation-based VB remains accurate for $\rho\leq 0.5$, with mean $F_1\geq 0.990$. Stronger correlation increases both false positives and false negatives, with inactive neighbors increasingly selected in place of true signals. At $\rho=0.8$, activation-based VB retains a higher mean $F_1$ than Lasso-CV ($\lambda_{\mathrm{1se}}$), $0.772$ versus $0.509$, although its mean estimation error, $1.055$, exceeds the $0.840$ of Lasso-CV ($\lambda_{\min}$). RS-VB is similar, with $0.783$ and $0.993$.

At $\rho=0.9$, the mean $F_1$ values of activation-based VB and Lasso-CV ($\lambda_{\mathrm{1se}}$) are $0.478$ and $0.461$. Their paired difference is $0.017\pm0.200$, and activation-based VB has the higher $F_1$ in $52.4\%$ of replications and the lower in $46.2\%$, so neither procedure has a clear advantage. RS-VB reaches $0.509$. The optimization gap is again large: the true-support initialization reduces the mean false-negative count from $5.23$ to $0.16$ and reaches a larger ELBO in $99.2\%$ of replications. Thus, under strong correlation, the results depend substantially on the initialization of the algorithm.

\paragraph{Computing time.}
Table~\ref{tab:runtime} in Appendix~\ref{app:tables} reports the seconds
needed to process one dataset. The activation-based VB column is
Algorithm~\ref{alg:cavi} run to convergence, followed by thresholding. RS-VB
was timed in a separate run on the same datasets, whose activation-based VB means
differ from the table by at most $3\%$. The Lasso-CV ($10^{-6}$) column is the complete procedure described above,
namely the tenfold CV path and the final refits; one run yields both the
$\lambda_{\min}$ and the $\lambda_{\mathrm{1se}}$ estimates. The Lasso-CV
($10^{-4}$) column repeats this procedure with scikit-learn's default
tolerance $10^{-4}$ and iteration cap of $1000$, for the path and the refits
alike. Its supports agree with those of the main study in $65.2\%$ of the
timed runs for $\lambda_{\min}$ and in $86.5\%$ for $\lambda_{\mathrm{1se}}$,
so this column shows a cheaper variant, not the procedure reported in the
tables above. The last column is one Lasso fit at the selected
$\lambda_{\min}$ with tolerance $10^{-6}$, which is the cost of a single fit
without tuning. Activation-based VB, RS-VB, and the single fit are timed as the
fastest of three runs on each dataset, and each Lasso-CV run is timed once.

\begin{figure}[H]
\centering
\includegraphics[width=\linewidth]{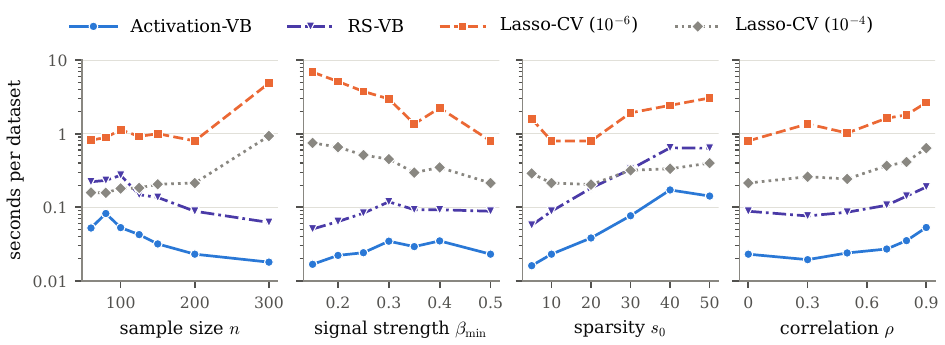}
\caption{Mean computing time per dataset over $10$ replications (log scale), as in Table~\ref{tab:runtime}.}
\label{fig:runtime}
\end{figure}

From Table~\ref{tab:runtime} and Figure~\ref{fig:runtime}, the mean time of activation-based VB is below $0.2$
seconds in every setting. It is largest for dense supports, $0.172$ seconds
at $s_0=40$ and $0.142$ at $s_0=50$, against $0.023$ at the base setting.
Lasso-CV ($10^{-6}$) instead slows down as the signal weakens, from $0.80$
seconds at $\beta_{\min}=0.5$ to $6.86$ at $\beta_{\min}=0.15$. In every
setting activation-based VB is the fastest of the four methods: the other mean time
is $2.7$ to $5.1$ times as long for RS-VB, $10.8$ to $408$ times for Lasso-CV
($10^{-6}$), and $1.9$ to $52$ times for Lasso-CV ($10^{-4}$). Thus the two VB
methods differ little in accuracy, but activation-based VB, with its closed-form
updates, is clearly faster; with the Brent search of the authors' R code,
RS-VB takes $15.7$ to $32.8$ times as long. One Lasso fit at a fixed penalty is $6.7$
to $38$ times faster than activation-based VB, but it does not include the choice
of the penalty.

\paragraph{Role of the prior calibration.}
We examine how much of the advantage of activation-based VB comes from
the calibrated activation prior. In the setting
$(n,d,s_0,\beta_{\min},\rho)=(200,1000,10,0.5,0)$ with unit noise
variance, we refit activation-based VB to the same $500$ datasets with the
non-informative activation prior $a_\pi^0=b_\pi^0=1$. Then
$\eta=\mathbb E_\Pi[\pi_j]=1/2$, and the prior penalty on the support
size, $\log\{(1-\eta)/\eta\}$, is zero. Following the initialization rule
above, the activation probabilities start at the new prior mean,
$\gamma_j=1/2$. All other hyperparameters, the initialization of the
remaining factors, the stopping rule, and the threshold $t_n$ are
unchanged. This prior violates Assumption~\ref{ass:inclusion}, so
Theorems~\ref{thm:main} and~\ref{thm:support} do not apply.
Table~\ref{tab:flat-prior} in Appendix~\ref{app:tables} compares the two priors with RS-VB and the Lasso, including the
exact-recovery indicator $E$ and the estimation error.

Without the prior calibration, activation-based VB still outperforms both Lasso
procedures. Its mean $F_1$-score is $0.859$, compared with $0.297$ and
$0.598$; in paired comparisons, its $F_1$-score is higher in $100\%$ and
$96.2\%$ of replications, respectively. Its estimation error is smaller in
$85.6\%$ and $92.2\%$ of replications, with paired differences
$-0.146\pm0.131$ and $-0.226\pm0.154$. It also
selects far fewer inactive variables: $3.46$ false positives on average,
compared with $54.27$ and $15.92$. The advantage over the Lasso therefore
does not rest only on a prior that favors small models.

Compared with the calibrated prior, however, the non-informative prior
admits many more errors. All true variables are still selected, but the
mean number of false positives rises from $0.01$ to $3.46$, at least one
false positive occurs in $95.6\%$ of replications (median $3$, maximum
$12$), and the exact-recovery rate falls from $93.2\%$ to $4.4\%$. The mean
estimation error more than doubles, from $0.243$ to $0.530$, and the
expected number of activated coordinates, $\sum_j\gamma_j$, is $34.4$
on average instead of $10.0$. The
median probability model $\{j:\gamma_j>1/2\}$ behaves similarly, with
$4.48$ false positives on average and exact recovery in $1.8\%$ of
replications, so the additional activations are not caused by the
threshold. Nor do they reflect an optimization failure: started at the true
support, the algorithm still selects $3.38$ false positives on average, and
its ELBO is more than one unit higher in only
$1.6\%$ of replications. The false positives are a property of the
variational optimum under this prior.

This is the behavior described in Remark~\ref{rem:role-inclusion}. At
$(n,d)=(200,1000)$, the multiplicity term is
$\log d-\frac12\log n\approx4.26$ and the slab constant is
$c\approx-0.64$. For an inactive coordinate, the prior log-odds
$\overline{\ell}_{\pi,j}$ is about $\psi(1)-\psi(2)=-1$ under the non-informative
prior, so the activation log-odds of the irrelevant coordinate most
correlated with the noise is about $4.26-0.64-1\approx2.6>0$, and the most
correlated irrelevant variables are activated. Under the calibrated prior
the prior log-odds is about $\psi(1)-\psi(d^{1.05})\approx-7.8$, which gives
about $-4.2$, and irrelevant variables are rarely activated.

\section{Discussion}\label{sec:conclusion}

We proposed activation-based VB, a structured variational Bayes method for
high-dimensional sparse linear regression with closed-form coordinate updates,
and showed that the computed variational posterior and its mean attain the
radius $\sqrt{s_0\log d/n}$, up to a design-dependent
factor, and that thresholding the mean gives an $F_1$-score close to one when the
signal-to-noise ratio is large. The guarantees are stated on the event that
the ELBO of the computed distribution is within a multiple of $s_0\log d$ of its
supremum, so they describe the output of the algorithm.

The scope of these results is limited in two respects. First, the theory
covers the sparse regime \eqref{eq-sparse} with a well-conditioned design matrix and a
known noise variance. Second, it does not bound the probability of the event
$\mathcal A_n$, that is, the optimization gap of CAVI itself; the experiments
indicate that this gap matters for dense supports and strongly correlated
predictors, where runs initialized at the true support reach a larger ELBO.
Existing convergence analyses of CAVI \citep{bhattacharya2025,pati2026} do not
cover sparse regression with $d>n$. Bounding the optimization gap of CAVI in
this setting, developing more robust initialization strategies and update
orders \citep{rayszabo2022}, and treating an unknown noise variance, for
instance through a conjugate inverse-Gamma prior as in \citet{ormerod2017},
are natural directions for future work.

\section*{Acknowledgment}
During the preparation of this work, the authors used Claude Opus 5.5 for language polishing and readability, and take full responsibility for the final content.

\appendix
\numberwithin{equation}{section}

\section{Derivation of the Coordinate Updates}\label{VBI}

This section gives the derivations behind Section~\ref{sec:updates}, with the
notation introduced there. Throughout, $\mathbf Y$ and $\mathbf X$ are fixed,
and expectations are taken under the current factors. Since $\beta_j=z_jw_j$
and $z_j^2=z_j$, \eqref{eq:log-odds} gives
\begin{equation}\label{eq:app-beta-moments}
\mathbb E_Q[\beta_j]=\gamma_j\xi_j,
\qquad
\mathbb E_Q[\beta_j^2]=\gamma_j(\xi_j^2+\sigma_j^2),
\qquad
\Var_Q(\beta_j)=\gamma_j(\xi_j^2+\sigma_j^2)-\gamma_j^2\xi_j^2 .
\end{equation}

\subsection{Inactive Branch and Reduced ELBO}\label{app:vb-inactive}

\paragraph{Inactive branch.}
When $z_j=0$, the likelihood $p(\mathbf Y\mid\boldsymbol\Theta)$, which
depends on $w_j$ only through $z_jw_j$, does not depend on $w_j$. The only term
of \eqref{eq:elbo-explicit} that involves the inactive branch is therefore
\[
-(1-\gamma_j)\,\mathbb E_{q(\mu_j)q(\alpha_j)}\Bigl[\operatorname{KL}\bigl(
q(\cdot\mid z_j=0,\mu_j,\alpha_j)\parallel p(\cdot\mid\mu_j,\alpha_j)\bigr)\Bigr]
\le0 .
\]
For $\gamma_j<1$, this term attains its maximum value zero if and only if
\eqref{eq:inactive} holds.

\paragraph{Reduced ELBO.}
By \eqref{eq:inactive},
$\log p(w_j\mid\mu_j,\alpha_j)-\log q(w_j\mid z_j=0,\mu_j,\alpha_j)=0$, so for
both values of $z_j$,
\begin{equation}\label{eq:app-slab-identity}
\log p(w_j\mid\mu_j,\alpha_j)-\log q(w_j\mid z_j,\mu_j,\alpha_j)
=z_j\bigl\{\log p(w_j\mid\mu_j,\alpha_j)-\log q(w_j\mid z_j=1)\bigr\}.
\end{equation}
Substituting \eqref{eq:app-slab-identity} into \eqref{eq:elbo-explicit} gives
\eqref{eq:elbo-reduced}.

\paragraph{Scope of the standard update.}
For a mean-field family
$q(\boldsymbol\Theta)=\prod_{b=1}^Bq_b(\boldsymbol\theta_b)$, the factor $q_b$
that maximizes the ELBO with the other factors fixed satisfies
\citep{blei2017}
\[
\log q_b^\star(\boldsymbol\theta_b)
=\mathbb E_{q_{-b}}\bigl[\log p(\mathbf Y,\boldsymbol\Theta)\bigr]+\mathrm{const},
\]
where $\mathbb E_{q_{-b}}$ denotes expectation under all factors other than
$q_b$. The derivation uses only two properties: (i) the entropy
$-\mathbb E_{q_b}[\log q_b(\boldsymbol\theta_b)]$ enters the ELBO with
coefficient one, and (ii) no other factor depends on $\boldsymbol\theta_b$. As
noted in Section~\ref{sec:updates}, both properties hold in
\eqref{eq:elbo-reduced} for $q(\pi_j)$, $q(\mu_j)$, and $q(\alpha_j)$, with
$\bar p$ in place of $p$, which gives \eqref{eq:cavi-bar}, whereas (i) fails
for $q(w_j\mid z_j=1)$ and (ii) fails for $q(z_j)$. These two factors are
updated by maximizing the ELBO directly in Appendices~\ref{app:vb-w}
and~\ref{app:vb-z}.

\subsection{Active Slab Update\texorpdfstring{: $\xi_j$ and $\sigma_j^2$}{}}\label{app:vb-w}

\paragraph{Objective.}
Fix all factors except $q(w_j\mid z_j=1)$, so that $\gamma_j$ is fixed. In
\eqref{eq:elbo-reduced}, only the likelihood and the terms involving block $j$
depend on $q(w_j\mid z_j=1)$:
\[
\operatorname{ELBO}(Q)
=\mathbb E_Q\bigl[\log p(\mathbf Y\mid\boldsymbol\Theta)\bigr]
+\mathbb E_Q\bigl[z_j\log p(w_j\mid\mu_j,\alpha_j)\bigr]
-\mathbb E_Q\bigl[z_j\log q(w_j\mid z_j=1)\bigr]+\mathrm{const}.
\]
Under \eqref{eq:family}, $z_j$ is independent of all other variables
except $w_j$, so each expectation splits as
$\mathbb E_Q[f]=(1-\gamma_j)\,\mathbb E_Q[f\mid z_j=0]+\gamma_j\,\mathbb E_Q[f\mid z_j=1]$.
On the branch $z_j=0$, the term $z_jw_j\mathbf x_j$ vanishes from the
likelihood and the last two integrands are zero, so this branch does not
depend on $q(w_j\mid z_j=1)$. On the branch $z_j=1$, $w_j$ is independent of
$(\mu_j,\alpha_j)$. Hence the part of the ELBO that depends on
$q(w_j\mid z_j=1)$ is $\gamma_j\mathcal L_j^{(1)}+\mathrm{const}$, where
\begin{equation}\label{eq:app-w-L1}
\begin{aligned}
\mathcal L_j^{(1)}
={}&\mathbb E_Q\bigl[\log p(\mathbf Y\mid\boldsymbol\Theta)\bigm|z_j=1\bigr]
+\mathbb E_{q(w_j\mid z_j=1)q(\mu_j)q(\alpha_j)}\bigl[\log p(w_j\mid\mu_j,\alpha_j)\bigr]\\
&-\mathbb E_{q(w_j\mid z_j=1)}\bigl[\log q(w_j\mid z_j=1)\bigr].
\end{aligned}
\end{equation}
We evaluate the first two terms.

\paragraph{Likelihood term.}
Fix $z_j=1$ and center every other coordinate $z_kw_k$, $k\neq j$, at its
variational mean $\gamma_k\xi_k$. With the partial residual \eqref{eq:residual},
\[
\mathbf Y-\sum_{k=1}^d\mathbf x_kz_kw_k
=(\mathbf r_{-j}-\mathbf x_jw_j)
-\sum_{k\neq j}\mathbf x_k(z_kw_k-\gamma_k\xi_k).
\]
The centered terms have mean zero and are independent of each other and
of $w_j$, so all cross terms vanish in expectation. By
\eqref{eq:app-beta-moments},
\begin{equation}\label{eq:app-w-expected-square}
\mathbb E_Q\Bigl[\Bigl\|\mathbf Y-\sum_{k=1}^d\mathbf x_kz_kw_k\Bigr\|_2^2
\Bigm|z_j=1,w_j\Bigr]
=\|\mathbf r_{-j}-\mathbf x_jw_j\|_2^2
+\sum_{k\neq j}\|\mathbf x_k\|_2^2\bigl\{\gamma_k(\xi_k^2+\sigma_k^2)-\gamma_k^2\xi_k^2\bigr\}.
\end{equation}
The last sum does not depend on $w_j$. Expanding
\[
\|\mathbf r_{-j}-\mathbf x_jw_j\|_2^2
=\|\mathbf r_{-j}\|_2^2
-2(\mathbf x_j^\top\mathbf r_{-j})\,w_j
+\|\mathbf x_j\|_2^2\,w_j^2
\]
and multiplying by $-\frac12$,
\begin{equation}\label{eq:app-w-like}
\mathbb E_Q\bigl[\log p(\mathbf Y\mid\boldsymbol\Theta)\bigm|z_j=1,w_j\bigr]
=(\mathbf x_j^\top\mathbf r_{-j})\,w_j
-\frac12\|\mathbf x_j\|_2^2\,w_j^2+\mathrm{const}.
\end{equation}

\paragraph{Slab prior term.}
The slab prior log-density is
\[
\log p(w_j\mid\mu_j,\alpha_j)
=\frac12\log\alpha_j-\frac12\log(2\pi)-\frac{\alpha_j}2(w_j-\mu_j)^2 .
\]
Only the quadratic depends on $w_j$. Expanding it,
$-\frac{\alpha_j}2(w_j-\mu_j)^2
=-\frac{\alpha_j}2w_j^2+\alpha_j\mu_jw_j-\frac{\alpha_j}2\mu_j^2$, and
taking expectations under $q(\mu_j)q(\alpha_j)$, under which $\mu_j$ and
$\alpha_j$ are independent, so that
$\mathbb E_{q(\mu_j)q(\alpha_j)}[\alpha_j\mu_j]=\bar\alpha_jm_{\mu,j}$,
\begin{equation}\label{eq:app-w-prior}
\mathbb E_{q(\mu_j)q(\alpha_j)}\bigl[\log p(w_j\mid\mu_j,\alpha_j)\bigr]
=-\frac{\bar\alpha_j}2\,w_j^2+\bar\alpha_jm_{\mu,j}\,w_j
+\mathrm{const}.
\end{equation}

\paragraph{Variational derivative.}
By \eqref{eq:app-w-like} and \eqref{eq:app-w-prior}, the sum of the first two
terms of \eqref{eq:app-w-L1} equals
$\mathbb E_{q(w_j\mid z_j=1)}[K_j(w_j)]+\mathrm{const}$, with $K_j$ in
\eqref{eq:Kj}. Hence the part of the ELBO that depends on $q(w_j\mid z_j=1)$ is the
functional
\begin{equation}\label{eq:app-w-J}
\mathcal J
=\gamma_j\int q(w_j\mid z_j=1)\bigl\{K_j(w_j)-\log q(w_j\mid z_j=1)\bigr\}\,dw_j
+\mathrm{const}.
\end{equation}
We maximize $\mathcal J$ subject to $\int q(w_j\mid z_j=1)\,dw_j=1$. With a Lagrange
multiplier $\omega$, the Lagrangian is
\[
\widetilde{\mathcal J}
=\gamma_j\int q(w_j\mid z_j=1)\bigl\{K_j(w_j)-\log q(w_j\mid z_j=1)\bigr\}\,dw_j
+\omega\Bigl(\int q(w_j\mid z_j=1)\,dw_j-1\Bigr),
\]
and its variational derivative with respect to $q(w_j\mid z_j=1)$ is
\[
\frac{\delta\widetilde{\mathcal J}}{\delta q(w_j\mid z_j=1)}
=\gamma_j\bigl\{K_j(w_j)-\log q(w_j\mid z_j=1)-1\bigr\}+\omega .
\]
Algorithm~\ref{alg:cavi} initializes $\gamma_j\in(0,1)$, and the
activation update \eqref{eq:app-z-update-raw} keeps $\gamma_j$ in
$(0,1)$, so $\gamma_j>0$. Setting the derivative to zero and dividing by
$\gamma_j$ gives
\begin{equation}\label{eq:app-w-logkernel}
\log q^\star(w_j\mid z_j=1)=K_j(w_j)+\frac{\omega}{\gamma_j}-1
=K_j(w_j)+\mathrm{const},
\end{equation}
where the constant is fixed by normalization. The stationary point is the
maximizer, because the entropy is strictly concave in $q(w_j\mid z_j=1)$ and
the remaining terms of $\mathcal J$ are linear in $q(w_j\mid z_j=1)$.

\paragraph{Gaussian update.}
Equation~\eqref{eq:app-w-logkernel} is the log-kernel of a univariate
Gaussian. Completing the square,
$K_j(w_j)=-(w_j-\xi_j)^2/(2\sigma_j^2)+\mathrm{const}$, so
$q^\star(w_j\mid z_j=1)=\mathcal N(\xi_j,\sigma_j^2)$ with
\begin{equation}\label{eq:app-update-w}
\sigma_j^{-2}=\|\mathbf x_j\|_2^2+\bar\alpha_j,
\qquad
\xi_j=\sigma_j^2\bigl(\mathbf x_j^\top\mathbf r_{-j}
+\bar\alpha_jm_{\mu,j}\bigr).
\end{equation}
This is step~(b) of Algorithm~\ref{alg:cavi}.

\subsection{Activation Update\texorpdfstring{: $\gamma_j$}{}}\label{app:vb-z}

\paragraph{Objective.}
The terms of \eqref{eq:elbo-reduced} that involve $z_j$ are
\begin{equation}\label{eq:app-z-Lj}
\mathcal L_j
=\mathbb E_Q[\log p(z_j\mid\pi_j)]-\mathbb E_{q(z_j)}[\log q(z_j)]+T_j,
\end{equation}
where
\[
T_j:=\mathbb E_Q\bigl[\log p(\mathbf Y\mid\boldsymbol\Theta)\bigr]
+\mathbb E_Q\bigl[z_j\bigl\{\log p(w_j\mid\mu_j,\alpha_j)
-\log q(w_j\mid z_j=1)\bigr\}\bigr].
\]
Since $q(z_j)$ is the $\operatorname{Bernoulli}(\gamma_j)$ mass function and
$z_j$ is independent of $\pi_j$ under \eqref{eq:family},
\begin{align}
\mathbb E_Q[\log p(z_j\mid\pi_j)]
&=\gamma_j\,\overline{\ell}_{\pi,j}+\mathbb E_{q(\pi_j)}[\log(1-\pi_j)],
\label{eq:app-z-prior}\\
-\mathbb E_{q(z_j)}[\log q(z_j)]
&=-\gamma_j\log\gamma_j-(1-\gamma_j)\log(1-\gamma_j).
\label{eq:app-z-entropy}
\end{align}
Conditioning $T_j$ on $z_j$, and noting that the second term vanishes for
$z_j=0$, gives $T_j=(1-\gamma_j)B_j+\gamma_jT_j^{(1)}=\gamma_j\mathcal V_j+B_j$,
where
\[
B_j:=\mathbb E_Q\bigl[\log p(\mathbf Y\mid\boldsymbol\Theta)\bigm|z_j=0\bigr],
\]
\[
T_j^{(1)}:=\mathbb E_Q\bigl[\log p(\mathbf Y\mid\boldsymbol\Theta)
+\log p(w_j\mid\mu_j,\alpha_j)-\log q(w_j\mid z_j=1)\bigm|z_j=1\bigr],
\]
and $\mathcal V_j=T_j^{(1)}-B_j$ is defined in Section~\ref{sec:updates}.
Neither $B_j$ nor $\mathcal V_j$ depends on $\gamma_j$. Combining with
\eqref{eq:app-z-prior} and \eqref{eq:app-z-entropy} gives
\eqref{eq:gamma-objective}. It remains to evaluate $\mathcal V_j$.

\paragraph{Gain from activation.}
When $z_j=0$, the term $z_jw_j\mathbf x_j$ vanishes, and
$\mathbf Y-\sum_{k=1}^d\mathbf x_kz_kw_k
=\mathbf r_{-j}-\sum_{k\neq j}\mathbf x_k(z_kw_k-\gamma_k\xi_k)$.
As in \eqref{eq:app-w-expected-square}, the cross terms vanish and
\begin{equation}\label{eq:app-z-baseline}
B_j=-\frac n2\log(2\pi)-\frac12\|\mathbf r_{-j}\|_2^2
-\frac12\sum_{k\neq j}\|\mathbf x_k\|_2^2
\bigl\{\gamma_k(\xi_k^2+\sigma_k^2)-\gamma_k^2\xi_k^2\bigr\}.
\end{equation}
For the likelihood part of $T_j^{(1)}$, subtracting $B_j$ and using
\eqref{eq:app-w-expected-square} and the expansion preceding
\eqref{eq:app-w-like},
\begin{align}
\mathbb E_Q\bigl[\log p(\mathbf Y\mid\boldsymbol\Theta)\bigm|z_j=1\bigr]-B_j
&=\mathbb E_{q(w_j\mid z_j=1)}\Bigl[(\mathbf x_j^\top\mathbf r_{-j})w_j
-\frac12\|\mathbf x_j\|_2^2w_j^2\Bigr]\notag\\
&=(\mathbf x_j^\top\mathbf r_{-j})\xi_j
-\frac12\|\mathbf x_j\|_2^2(\xi_j^2+\sigma_j^2).\label{eq:app-z-active-lik}
\end{align}
For the slab prior, $\alpha_j$ is independent of $(w_j,\mu_j)$ given $z_j=1$, so
\[
\mathbb E_Q\bigl[\log p(w_j\mid\mu_j,\alpha_j)\bigm|z_j=1\bigr]
=\frac12\overline{\ell}_{\alpha,j}-\frac12\log(2\pi)
-\frac{\bar\alpha_j}2\,\mathbb E_Q\bigl[(w_j-\mu_j)^2\bigm|z_j=1\bigr],
\]
and, because $w_j$ is independent of $\mu_j$ given $z_j=1$,
\begin{equation}\label{eq:app-second-moment}
\mathbb E_Q\bigl[(w_j-\mu_j)^2\bigm|z_j=1\bigr]
=(\xi_j-m_{\mu,j})^2+\sigma_j^2+v_{\mu,j}.
\end{equation}
The entropy of $q(w_j\mid z_j=1)=\mathcal N(\xi_j,\sigma_j^2)$ is
$\frac12\log(2\pi e\,\sigma_j^2)
=\frac12\log(2\pi)+\frac12+\frac12\log \sigma_j^2$. Adding the two cancels the
common $\frac12\log(2\pi)$:
\begin{align}
&\mathbb E_Q\bigl[\log p(w_j\mid\mu_j,\alpha_j)-\log q(w_j\mid z_j=1)\bigm|z_j=1\bigr]\notag\\
&\qquad=\frac12\overline{\ell}_{\alpha,j}+\frac12\log \sigma_j^2+\frac12
-\frac{\bar\alpha_j}2\bigl[(\xi_j-m_{\mu,j})^2+\sigma_j^2+v_{\mu,j}\bigr].
\label{eq:app-z-active-slab}
\end{align}
Adding \eqref{eq:app-z-active-lik} and \eqref{eq:app-z-active-slab},
\begin{equation}\label{eq:app-z-V1}
\mathcal V_j
=(\mathbf x_j^\top\mathbf r_{-j})\xi_j
-\frac12\|\mathbf x_j\|_2^2(\xi_j^2+\sigma_j^2)+\frac12\overline{\ell}_{\alpha,j}+\frac12\log \sigma_j^2+\frac12
-\frac{\bar\alpha_j}2\bigl[(\xi_j-m_{\mu,j})^2+\sigma_j^2+v_{\mu,j}\bigr].
\end{equation}

\paragraph{Bernoulli update.}
Denote by $\mathcal L_j(\gamma_j)$ the function \eqref{eq:gamma-objective}.
Differentiating,
\[
\frac{d\mathcal L_j}{d\gamma_j}
=\overline{\ell}_{\pi,j}+\mathcal V_j+\log\frac{1-\gamma_j}{\gamma_j},
\qquad
\frac{d^2\mathcal L_j}{d\gamma_j^2}=-\frac1{\gamma_j(1-\gamma_j)}<0 .
\]
Setting the first derivative to zero yields the variational log-odds
\begin{equation}\label{eq:app-z-update-raw}
\log\frac{\gamma_j}{1-\gamma_j}=\zeta_j:=\overline{\ell}_{\pi,j}+\mathcal V_j,
\qquad\text{equivalently}\qquad
\gamma_j=\frac1{1+\exp(-\zeta_j)}.
\end{equation}
Since $\mathcal L_j$ is strictly concave in $\gamma_j$, this is the unique
maximizer, and it lies in $(0,1)$.

\paragraph{Simplified form.}
In Algorithm~\ref{alg:cavi}, step~(c) immediately follows step~(b), and
neither $\mathbf r_{-j}$ nor $q(\mu_j)$ and $q(\alpha_j)$ change
between the two steps. Hence $(\xi_j,\sigma_j^2)$ satisfies
\eqref{eq:app-update-w}, that is,
\begin{equation}\label{eq:app-z-optimality}
\|\mathbf x_j\|_2^2+\bar\alpha_j=\sigma_j^{-2},
\qquad
\mathbf x_j^\top\mathbf r_{-j}+\bar\alpha_jm_{\mu,j}
=\xi_j/\sigma_j^2 .
\end{equation}
Expanding
$(\xi_j-m_{\mu,j})^2=\xi_j^2-2\xi_jm_{\mu,j}+(m_{\mu,j})^2$
in \eqref{eq:app-z-V1} and grouping the terms in $\xi_j$, $\xi_j^2$, and
$\sigma_j^2$,
\begin{align*}
\mathcal V_j
&=\bigl(\mathbf x_j^\top\mathbf r_{-j}
+\bar\alpha_jm_{\mu,j}\bigr)\xi_j
-\frac12\bigl(\|\mathbf x_j\|_2^2+\bar\alpha_j\bigr)(\xi_j^2+\sigma_j^2)\\
&\quad+\frac12\overline{\ell}_{\alpha,j}+\frac12\log \sigma_j^2+\frac12
-\frac{\bar\alpha_j}2\bigl((m_{\mu,j})^2+v_{\mu,j}\bigr).
\end{align*}
By \eqref{eq:app-z-optimality}, the first line equals
$\xi_j^2/(2\sigma_j^2)-\frac12$. With
$\overline{\mu_j^2}=(m_{\mu,j})^2+v_{\mu,j}$,
\[
\mathcal V_j
=\frac12\overline{\ell}_{\alpha,j}+\frac12\log \sigma_j^2+\frac{\xi_j^2}{2\sigma_j^2}
-\frac12\bar\alpha_j\overline{\mu_j^2} .
\]
Substituting into \eqref{eq:app-z-update-raw} gives the form
\begin{equation}\label{eq:app-z-update}
\zeta_j=\overline{\ell}_{\pi,j}+\frac12\log \sigma_j^2+\frac12\overline{\ell}_{\alpha,j}
+\frac{\xi_j^2}{2\sigma_j^2}-\frac12\bar\alpha_j\overline{\mu_j^2},
\qquad
\gamma_j=\frac1{1+\exp(-\zeta_j)},
\end{equation}
which is the activation update in step~(c) of Algorithm~\ref{alg:cavi}.
The log-odds $\zeta_j$ consists of four contributions.
\begin{itemize}
\item \emph{Prior log-odds} $\overline{\ell}_{\pi,j}$. It measures how likely
$\beta_j$ is to be activated before the data are seen. Under the sparse
calibration of Assumption~\ref{ass:inclusion}, it is typically strongly
negative and expresses prior skepticism towards activating $\beta_j$.
\item \emph{Complexity penalty}
$\frac12(\overline{\ell}_{\alpha,j}+\log \sigma_j^2)
=\frac12\{\overline{\ell}_{\alpha,j}-\log(\|\mathbf x_j\|_2^2+\bar\alpha_j)\}$.
It is the cost of the additional free parameter $w_j$ introduced by an
active slab. It is always negative, because
$\overline{\ell}_{\alpha,j}\le\log\bar\alpha_j$ by Jensen's inequality.
\item \emph{Data-fit gain} $\xi_j^2/(2\sigma_j^2)\ge0$. It measures how much the
fit improves when $\mathbf x_j$ is used to explain the partial residual
$\mathbf r_{-j}$, and it grows with the correlation between
$\mathbf x_j$ and $\mathbf r_{-j}$.
\item \emph{Slab-center penalty} $-\frac12\bar\alpha_j\overline{\mu_j^2}\le0$.
Since $\xi_j/\sigma_j^2$ contains the term $\bar\alpha_jm_{\mu,j}$, the
data-fit gain increases when the slab center lies away from zero. This
penalty offsets that increase, so that a nonzero slab center alone
cannot trigger activation.
\end{itemize}
The variable $\beta_j$ is likely to be activated, that is, $\zeta_j>0$ and
$\gamma_j>1/2$, when the data-fit gain outweighs the other three
contributions.

\subsection{Conjugate Updates}\label{app:vb-conj}

By \eqref{eq:cavi-bar}, only the terms of \eqref{eq:pbar} that involve the
updated variable matter. The expectations below use
$\mathbb E_{q(z_j)}[z_j]=\gamma_j$, the independence of $z_j$, $\pi_j$,
$\mu_j$, and $\alpha_j$ under $Q$, and the independence of $w_j$ and
$(\mu_j,\alpha_j)$ given $z_j=1$.

\paragraph{Beta factor.}
The terms involving $\pi_j$ are
\[
\log p(z_j\mid\pi_j)+\log p(\pi_j)
=(a_\pi^0+z_j-1)\log\pi_j+(b_\pi^0-z_j)\log(1-\pi_j)+\mathrm{const}.
\]
Taking the expectation over $z_j$ gives the first line of
\eqref{eq:conj-kernels}, the log-density of
$\operatorname{Beta}(a_\pi^0+\gamma_j,\,b_\pi^0+1-\gamma_j)$. This is the
Beta update in step~(c) of Algorithm~\ref{alg:cavi}.

\paragraph{Normal factor.}
The terms involving $\mu_j$ are
\[
\log p(\mu_j)+z_j\log p(w_j\mid\mu_j,\alpha_j)
=-\frac{\tau_\mu^0}{2}(\mu_j-m_\mu^0)^2-z_j\frac{\alpha_j}2(w_j-\mu_j)^2+\mathrm{const}.
\]
Since
$\mathbb E_{q_{-\mu_j}}[z_j\alpha_j(w_j-\mu_j)^2]
=\gamma_j\bar\alpha_j\{(\xi_j-\mu_j)^2+\sigma_j^2\}$, this gives the second
line of \eqref{eq:conj-kernels}, that is,
\[
\log q^\star(\mu_j)
=-\frac12\bigl(\tau_\mu^0+\gamma_j\bar\alpha_j\bigr)\mu_j^2
+\bigl(\tau_\mu^0 m_\mu^0+\gamma_j\bar\alpha_j\xi_j\bigr)\mu_j+\mathrm{const}.
\]
Completing the square gives $q^\star(\mu_j)=\mathcal N(m_{\mu,j},v_{\mu,j})$
with the parameters in step~(d) of Algorithm~\ref{alg:cavi}.

\paragraph{Gamma factor.}
The terms involving $\alpha_j$ are
\[
\log p(\alpha_j)+z_j\log p(w_j\mid\mu_j,\alpha_j)
=(a_\alpha^0-1)\log\alpha_j-b_\alpha^0\alpha_j
+z_j\Bigl\{\frac12\log\alpha_j-\frac{\alpha_j}2(w_j-\mu_j)^2\Bigr\}
+\mathrm{const}.
\]
Taking expectations with \eqref{eq:app-second-moment} gives the third line of
\eqref{eq:conj-kernels}, the log-density of
$\operatorname{Gamma}(a_{\alpha,j},b_{\alpha,j})$ with the parameters in
step~(e) of Algorithm~\ref{alg:cavi}.

\section{Proofs of Theorems~\ref{thm:main} and~\ref{thm:support}}\label{app:proofs}

We write $\boldsymbol\varepsilon=\mathbf Y-\mathbf X\boldsymbol\beta_0$ and
$p(\mathbf Y\mid\boldsymbol\beta)$ for the likelihood $p(\mathbf Y\mid\boldsymbol\Theta)$,
which depends on $\boldsymbol\Theta$ only through $\boldsymbol\beta$.

\subsection{Supporting Lemmas}\label{app:lemmas}

The first lemma controls the inner products between the columns of the design
matrix and the noise.

\begin{lemma}
\label{lem:noise}
Define the high-probability noise event
\[
	\mathcal{T}_n = \left\{ \boldsymbol{\varepsilon} \in \mathbb{R}^n : \Vert\mathbf{X}^\top \boldsymbol{\varepsilon}\Vert_\infty \le 2\sqrt{n\log d} \right\}.
\]
Then, for every $\boldsymbol\beta_0\in\mathbb R^d$, the complementary probability satisfies 
\begin{equation*}
	\mathbb{P}_{\boldsymbol{\beta}_0}(\mathcal{T}_n^c) \le \frac{2}{d}.
\end{equation*}
\end{lemma}

\begin{proof}
Each $\mathbf{x}_j^\top \boldsymbol{\varepsilon}$ is a centered Gaussian random variable with variance $\|\mathbf{x}_j\|_2^2 \le n$. With $Z \sim \mathcal{N}(0, 1)$ and the tail bound $\mathbb{P}(|Z| > x) \le 2\exp(-x^2/2)$,
\[
\mathbb{P}_{\boldsymbol{\beta}_0}\big(|\mathbf{x}_j^\top \boldsymbol{\varepsilon}| > 2\sqrt{n\log d}\big) \le \mathbb{P}\big(|Z| > 2 \sqrt{\log d}\big)\le 2d^{-2}.
\]
A union bound over the $d$ columns gives
\begin{align*}
	\mathbb{P}_{\boldsymbol{\beta}_0}(\mathcal{T}_n^c) = \mathbb{P}_{\boldsymbol{\beta}_0}\big(\|\mathbf{X}^\top \boldsymbol{\varepsilon}\|_\infty > 2\sqrt{n\log d}\big) \le \frac{2}{d}.
\end{align*}
\end{proof}

The next lemma provides the oracle distribution that serves as a benchmark in
the ELBO comparison.

\begin{lemma}
\label{lem:oracle}
Under Assumptions~\ref{ass:inclusion} and \ref{ass:slab}, let $C_{4}$ be the constant in \eqref{eq:Coracle}.
Then, for all sufficiently large $d$, there is a distribution $Q^\star\in\mathcal Q$, independent of $\mathbf Y$, that satisfies
$\mathbb E_{Q^\star}[\boldsymbol\beta]=\boldsymbol\beta_0$ and
\begin{equation}\label{eq:oracle-objective}
\frac12\mathbb E_{Q^\star}\left[
\|\mathbf X(\boldsymbol\beta-\boldsymbol\beta_0)\|_2^2\right]
+\operatorname{KL}(Q^\star\parallel\Pi)
\le C_{4}s_0\log d.
\end{equation}
\end{lemma}

\begin{proof}
\emph{Step 1.}
Fix $\boldsymbol\beta_0$. We construct $Q^\star$ coordinatewise; it may
assign activation probabilities at the endpoints of $[0,1]$. Let
$z_j^\star:=\mathbbm{1}_{\{j\in S_0\}}$ and set, for $j=1,\ldots,d$,
\[
Q^\star(z_j=1)=z_j^\star,
\qquad
Q^\star(\pi_j)=\operatorname{Beta}(a_\pi^0+z_j^\star,b_\pi^0+1-z_j^\star).
\]
For $j\in S_0$, let
\begin{align}\label{eq:oracle-factors}
    Q^\star(\mu_j)=\mathcal{N}(\beta_{0,j},(\tau_\mu^0)^{-1}),\qquad
Q^\star(w_j\mid z_j=1)=\mathcal{N}(\beta_{0,j},(\sigma_j^\star)^2),\qquad
(\sigma_j^\star)^2:=\frac{1}{1+n+\bar\alpha},
\end{align}
so that
$n(\sigma_j^\star)^2\le1$, $\bar\alpha (\sigma_j^\star)^2\le1$, and, since
$1+n+\bar\alpha\le(1+n)(1+\bar\alpha)\le d(1+\bar\alpha)$ by $n<d$,
$-\log (\sigma_j^\star)^2\le\log d+\log(1+\bar\alpha)$. For $j\notin S_0$, take $Q^\star(\mu_j)$ equal to its
normal prior and use the conditional prior for
$Q^\star(w_j\mid z_j=0,\mu_j,\alpha_j)$. Retain the Beta factors specified
above and take $Q^\star(\alpha_j)$ equal to its Gamma prior for every $j$.

\emph{Step 2.}
We bound $\operatorname{KL}(Q^\star\parallel\Pi(\cdot))$ factor by
factor, starting with the activation factors. Write
$Q^\star_{z_j,\pi_j}$ and $\Pi_{z_j,\pi_j}$ for the marginal laws of
$(z_j,\pi_j)$ under the oracle and the prior, respectively.
Under the oracle, $z_j=z_j^\star$ almost surely and the density of
$\pi_j$ is the conditional prior density $p(\pi_j\mid z_j^\star)$.
The prior identity
$p(z_j^\star\mid\pi_j)p(\pi_j)
=p(\pi_j\mid z_j^\star)\Pi(z_j=z_j^\star)$ therefore gives
\begin{align*}
\operatorname{KL}(Q^\star_{z_j,\pi_j}\parallel\Pi_{z_j,\pi_j})
&=\mathbb E_{Q^\star(\pi_j)}
\left[\log\frac{p(\pi_j\mid z_j^\star)}
{p(z_j^\star\mid\pi_j)p(\pi_j)}\right]\\
&=\mathbb E_{Q^\star(\pi_j)}
\left[\log\frac{1}{\Pi(z_j=z_j^\star)}\right]
=-\log\Pi(z_j=z_j^\star).
\end{align*}
By Assumption~\ref{ass:inclusion}, for $j \in S_0$,
\[
    -\log \Pi(z_j=1) = -\log\eta
\le\kappa\log d+\log C_{1},
\]
and for $j\notin S_0$ and all sufficiently large $d$, $-\log(1-x)\le 2x$ for $x\le1/2$ gives
\[
    -\log \Pi(z_j=0) = -\log(1-\eta) \le 2\eta \le 2C_{1} d^{-\kappa}.
\]
Summing over $j$,
\begin{align*}
    \sum_{j=1}^d\operatorname{KL}(Q^\star_{z_j,\pi_j}\parallel\Pi_{z_j,\pi_j})
    &\le s_0(\kappa\log d+\log C_{1}) + (d-s_0)2C_{1} d^{-\kappa}\\
    &\le s_0\left(\kappa\log d+\log C_{1}\right)+2C_{1}d^{1-\kappa}.
\end{align*}
Since $\kappa>1$, for all sufficiently large $d$ we have $2C_{1} d^{1-\kappa} \le 1$ and $\log d\ge1$, so that
\[
    \sum_{j=1}^d\operatorname{KL}(Q^\star_{z_j,\pi_j}\parallel\Pi_{z_j,\pi_j}) \le (\kappa+\log C_{1}+1)\, s_0\log d.
\]

\emph{Step 3.}
We bound the location and slab factors and combine them with the
activation bound of Step~2.
By Assumption~\ref{ass:slab}, we have
\[
\sum_{j\in S_0}\operatorname{KL}\left(\mathcal{N}(\beta_{0,j},(\tau_\mu^0)^{-1})\parallel\mathcal{N}(m_\mu^0,(\tau_\mu^0)^{-1})\right)
=\frac{\tau_\mu^0}{2}\|\boldsymbol{\beta}_{0,S_0}-m_\mu^0\mathbf{1}\|_2^2
\le \frac{\tau_\mu^0}{2} C_{2} s_0\log d.
\]
For $j \in S_0$, the Gaussian KL formula and the independence of $\mu_j$ and $\alpha_j$ under $Q^\star$ give
\begin{align*}
&\mathbb{E}_{Q^\star}\!\left[\operatorname{KL}\left(\mathcal{N}(\beta_{0,j},(\sigma_j^\star)^2)\parallel\mathcal{N}(\mu_j,\alpha_j^{-1})\right)\right]\\
&\quad= \mathbb{E}_{Q^\star} \left[ \tfrac12 \left( -\log \alpha_j - 2\log \sigma_j^\star - 1 + \alpha_j\{(\sigma_j^\star)^2 + (\beta_{0,j} - \mu_j)^2\} \right) \right] \\
&\quad= \tfrac12 \left( -\mathbb{E}_{Q^\star}[\log \alpha_j] - 2\log \sigma_j^\star - 1 + \bar{\alpha}\{(\sigma_j^\star)^2 + (\tau_\mu^0)^{-1}\} \right).
\end{align*}
Since $Q^\star(\alpha_j)$ is the Gamma prior,
$-\mathbb E_{Q^\star}[\log\alpha_j]=\log b_\alpha^0-\psi(a_\alpha^0)$. By the
properties of $(\sigma_j^\star)^2$ in Step~1 and $\log d\ge1$, this term is at most
\[
\frac12\log d+\frac12\left\{\log b_\alpha^0-\psi(a_\alpha^0)
+\log(1+\bar\alpha)+\frac{\bar\alpha}{\tau_\mu^0}\right\}
\le\frac{1+c_\alpha}{2}\log d,
\]
where
\[
c_\alpha:=\bigl|\log b_\alpha^0-\psi(a_\alpha^0)\bigr|
+\log(1+\bar\alpha)+\frac{\bar\alpha}{\tau_\mu^0}.
\]
Summing over $S_0$ and adding the activation and location bounds gives
\begin{equation}\label{eq:oracle-prior-kl}
\operatorname{KL}(Q^\star\parallel\Pi(\cdot))\le \left(\kappa+\log C_{1}+1 + \frac{\tau_\mu^0}{2}C_{2} + \frac{1+c_\alpha}{2}\right)s_0\log d.
\end{equation}

\emph{Step 4.}
We compute the expected prediction error under $Q^\star$, using that
the coordinates are independent and centered at $\boldsymbol\beta_0$.
Under $Q^\star$, the coordinates are independent, $\beta_j=0$ almost
surely for $j\notin S_0$, and $\beta_j\sim\mathcal N(\beta_{0,j},(\sigma_j^\star)^2)$ for
$j\in S_0$. In particular,
$\mathbb E_{Q^\star}[\boldsymbol\beta]=\boldsymbol\beta_0$, and the cross
terms vanish:
\begin{align*}
\frac12\mathbb E_{Q^\star}
\left[\|\mathbf X(\boldsymbol\beta-\boldsymbol\beta_0)\|_2^2\right]
&=\frac12\sum_{j\in S_0}\sum_{k\in S_0}
\mathbf x_j^\top\mathbf x_k\,
\mathbb E_{Q^\star}
\left[(\beta_j-\beta_{0,j})(\beta_k-\beta_{0,k})\right]\\
&=\frac12\sum_{j\in S_0}\|\mathbf x_j\|_2^2 \,
\mathbb E_{Q^\star}
\left[(\beta_j-\beta_{0,j})^2\right] =\frac12\sum_{j\in S_0}\|\mathbf x_j\|_2^2(\sigma_j^\star)^2\\
&\le\frac{s_0n}
{2(1+n+\bar\alpha)}
\le\frac{s_0}{2}\le \frac12s_0\log d.
\end{align*}
Together with \eqref{eq:oracle-prior-kl}, this gives
\[
\tfrac12\mathbb E_{Q^\star}\left[\|\mathbf X(\boldsymbol\beta-\boldsymbol\beta_0)\|_2^2\right]
+\operatorname{KL}(Q^\star\parallel\Pi)\le C_{4}s_0\log d,
\]
which is \eqref{eq:oracle-objective} because
$\kappa+\log C_{1}+1+\tau_\mu^0C_{2}/2+(1+c_\alpha)/2+1/2=C_{4}$.
This completes the proof.
\end{proof}

Lemma~\ref{lem:oracle} also bounds the KL divergence of the computed
distribution from the exact posterior, up to the optimization gap.

\begin{corollary}
\label{cor:vb-kl}
Under the conditions of Lemma~\ref{lem:oracle}, for all sufficiently
large $d$, every $\mathbf Y$, and any computed $\widetilde Q\in\mathcal Q$,
\begin{equation}\label{eq:vb-kl}
\operatorname{KL}\bigl(\widetilde Q\parallel\Pi(\cdot\mid\mathbf Y)\bigr)
\le C_{4}s_0\log d
+\log\frac{p(\mathbf Y)}{p(\mathbf Y\mid\boldsymbol\beta_0)}
+\Delta_{\rm opt}(\mathbf Y).
\end{equation}
\end{corollary}

\begin{proof}
Fix $\boldsymbol\beta_0$ and $\mathbf Y$, and let $Q^\star$ be the
distribution in Lemma~\ref{lem:oracle}. By Bayes' rule,
$d\Pi(\cdot\mid\mathbf Y)/d\Pi=p(\mathbf Y\mid\boldsymbol\beta)/p(\mathbf Y)$, so
\[
\log\frac{dQ^\star}{d\Pi(\cdot\mid\mathbf Y)}
=\log\frac{dQ^\star}{d\Pi}
-\log\frac{p(\mathbf Y\mid\boldsymbol\beta)}{p(\mathbf Y\mid\boldsymbol\beta_0)}
+\log\frac{p(\mathbf Y)}{p(\mathbf Y\mid\boldsymbol\beta_0)}.
\]
Integrating under $Q^\star$ gives
\begin{equation}\label{eq:posterior-kl}
\operatorname{KL}\bigl(Q^\star\parallel \Pi(\cdot\mid\mathbf{Y})\bigr)
=\operatorname{KL}(Q^\star\parallel\Pi)-\mathbb{E}_{Q^\star}\!\left[\log\frac{p(\mathbf{Y}\mid\boldsymbol{\beta})}{p(\mathbf{Y}\mid\boldsymbol{\beta}_0)}\right]
+\log\frac{p(\mathbf{Y})}{p(\mathbf{Y}\mid\boldsymbol{\beta}_0)}.
\end{equation}
With $\mathbf Y=\mathbf X\boldsymbol\beta_0+\boldsymbol\varepsilon$, for every
$\boldsymbol\beta$,
\begin{equation}\label{eq:loglik-ratio}
\begin{aligned}
\log\frac{p(\mathbf Y\mid\boldsymbol\beta_0)}{p(\mathbf Y\mid\boldsymbol\beta)}
&=\frac12\bigl\|\boldsymbol\varepsilon-\mathbf X(\boldsymbol\beta-\boldsymbol\beta_0)\bigr\|_2^2
-\frac12\|\boldsymbol\varepsilon\|_2^2\\
&=\frac12\|\mathbf X(\boldsymbol\beta-\boldsymbol\beta_0)\|_2^2
-\boldsymbol\varepsilon^\top\mathbf X(\boldsymbol\beta-\boldsymbol\beta_0).
\end{aligned}
\end{equation}
Since $\mathbb E_{Q^\star}[\boldsymbol\beta]=\boldsymbol\beta_0$, integrating
under $Q^\star$ removes the cross term, and \eqref{eq:posterior-kl} and
\eqref{eq:oracle-objective} give
\[
\begin{aligned}
\operatorname{KL}\bigl(Q^\star\parallel\Pi(\cdot\mid\mathbf Y)\bigr)
&=\frac12\mathbb E_{Q^\star}\left[
\|\mathbf X(\boldsymbol\beta-\boldsymbol\beta_0)\|_2^2\right]
+\operatorname{KL}(Q^\star\parallel\Pi)
+\log\frac{p(\mathbf Y)}{p(\mathbf Y\mid\boldsymbol\beta_0)}\\
&\le C_{4}s_0\log d+\log\frac{p(\mathbf Y)}{p(\mathbf Y\mid\boldsymbol\beta_0)}.
\end{aligned}
\]
The identity \eqref{eq:elbo}, applied to $\widetilde Q$ and $Q^\star$, gives
\[
\operatorname{KL}(\widetilde Q\parallel\Pi(\cdot\mid\mathbf Y))
=\operatorname{KL}(Q^\star\parallel\Pi(\cdot\mid\mathbf Y))
+\operatorname{ELBO}(Q^\star)
-\operatorname{ELBO}(\widetilde Q),
\]
and $\operatorname{ELBO}(Q^\star)-\operatorname{ELBO}(\widetilde Q)\le\Delta_{\rm opt}(\mathbf Y)$
by Definition~\ref{def:optimization}, since $Q^\star\in\mathcal Q$. Combining
the last two displays proves \eqref{eq:vb-kl}.
\end{proof}

The last lemma bounds the expected model size under the computed distribution.

\begin{lemma}
\label{lem:model-size}
Under Assumptions~\ref{ass:inclusion} and \ref{ass:slab}, let
$N_z=\sum_{j=1}^dz_j$. Then, for all sufficiently large $d$,
\begin{equation}\label{eq:model-size}
\mathbb P_{\boldsymbol\beta_0}\left(
\mathbb E_{\widetilde Q}[N_z]
\le\frac{2}{\kappa-1}\left\{(1+C_{1}+C_{4})\,s_0
+\frac{\Delta_{\rm opt}(\mathbf Y)}{\log d}\right\}\right)
\ge1-d^{-s_0}.
\end{equation}
\end{lemma}

\begin{proof}
\emph{Step 1.}
We bound the variational mean model size by the KL divergence from $\widetilde Q$
to the posterior and a weighted posterior mass.
Fix $\boldsymbol\beta_0$.
To bound $\mathbb E_{\widetilde Q}[N_z]$, write $c_\kappa:=(\kappa-1)/2>0$
and define
\[
W(\mathbf Y)
=\int d^{c_\kappa N_z}\,\Pi(d\boldsymbol\Theta\mid\mathbf Y),
\qquad
V(\mathbf Y)=\int d^{c_\kappa N_z}
\frac{p(\mathbf Y\mid\boldsymbol\beta)}
{p(\mathbf Y\mid\boldsymbol\beta_0)}\,\Pi(d\boldsymbol\Theta),
\]
and
\[
Z(\mathbf Y)
=\int
\frac{p(\mathbf Y\mid\boldsymbol\beta)}
     {p(\mathbf Y\mid\boldsymbol\beta_0)}
\,\Pi(d\boldsymbol\Theta)
=\frac{p(\mathbf Y)}{p(\mathbf Y\mid\boldsymbol\beta_0)},
\]
where $\beta_j=z_jw_j$. Since $0\le N_z\le d$, we have
$1\le W(\mathbf Y)\le d^{c_\kappa d}$. By Bayes' formula,
$\Pi(d\boldsymbol\Theta\mid\mathbf Y)
=p(\mathbf Y\mid\boldsymbol\beta)\,\Pi(d\boldsymbol\Theta)/p(\mathbf Y)$;
dividing the numerator and the denominator by $p(\mathbf Y\mid\boldsymbol\beta_0)$
gives $W(\mathbf Y)=V(\mathbf Y)/Z(\mathbf Y)$.
By the definition of KL divergence
and Jensen's inequality,
\begin{align*}
c_\kappa(\log d)\,\mathbb E_{\widetilde Q}[N_z]
-\operatorname{KL}\bigl(\widetilde Q\parallel\Pi(\cdot\mid\mathbf Y)\bigr)
&=
\mathbb E_{\widetilde Q}\left[
\log\frac{d^{c_\kappa N_z}p(\boldsymbol\Theta\mid\mathbf Y)}
{q(\boldsymbol\Theta)}
\right]\\
&\le
\log\int_{\{q>0\}}
d^{c_\kappa N_z}p(\boldsymbol\Theta\mid\mathbf Y)
\,d\boldsymbol\Theta\\
&\le \log W(\mathbf Y),
\end{align*}
that is,
\begin{equation}\label{eq:entropy}
c_\kappa(\log d)\,\mathbb E_{\widetilde Q}[N_z]
\le
\operatorname{KL}\bigl(\widetilde Q\parallel\Pi(\cdot\mid\mathbf Y)\bigr)
+\log W(\mathbf Y).
\end{equation}

\emph{Step 2.}
By \eqref{eq:vb-kl},
\[
\operatorname{KL}\bigl(\widetilde Q\parallel\Pi(\cdot\mid\mathbf Y)\bigr)
\le C_{4}s_0\log d+\log Z(\mathbf Y)+\Delta_{\rm opt}(\mathbf Y).
\]
Substituting this into \eqref{eq:entropy} and using
$\log W(\mathbf Y)=\log V(\mathbf Y)-\log Z(\mathbf Y)$ gives, for every
$\mathbf Y$,
\begin{equation}\label{eq:count-pointwise}
c_\kappa(\log d)\,\mathbb E_{\widetilde Q}[N_z]
\le
C_{4}s_0\log d+\Delta_{\rm opt}(\mathbf Y)+\log V(\mathbf Y).
\end{equation}

\emph{Step 3.}
For every fixed $\boldsymbol\Theta$,
\[
\mathbb E_{\boldsymbol\beta_0}
\left[
\frac{p(\mathbf Y\mid\boldsymbol\beta)}
     {p(\mathbf Y\mid\boldsymbol\beta_0)}
\right]
=\int_{\mathbb R^n}p(\mathbf y\mid\boldsymbol\beta)\,d\mathbf y
=1.
\]
After integrating out the independent $\pi_j$, the indicators
$z_j$ are independent $\operatorname{Bernoulli}(\eta)$ variables
under the prior. Tonelli's theorem therefore yields
\begin{equation}\label{eq:count-mgf}
\begin{aligned}
\mathbb E_{\boldsymbol\beta_0}\left[V(\mathbf Y)\right]
&=\int d^{c_\kappa N_z}\,\Pi(d\boldsymbol\Theta)
=\bigl(1+\eta(d^{c_\kappa}-1)\bigr)^d
\le\bigl(1+\eta d^{c_\kappa}\bigr)^d\\
&\le\exp\bigl(d\,\eta\,d^{c_\kappa}\bigr)
\le\exp\bigl(C_{1}d^{1-\kappa+c_\kappa}\bigr)
\le e^{C_{1}},
\end{aligned}
\end{equation}
where the second inequality uses $1+x\le e^x$, the third uses
$\eta\le C_1d^{-\kappa}$, and the last uses $1-\kappa+c_\kappa=-c_\kappa<0$. Markov's inequality then gives
\[
\mathbb P_{\boldsymbol\beta_0}\left(V(\mathbf Y)>e^{C_{1}}d^{s_0}\right)
\le\frac{\mathbb E_{\boldsymbol\beta_0}[V(\mathbf Y)]}{e^{C_{1}}d^{s_0}}
\le d^{-s_0}.
\]

\emph{Step 4.}
On the event $\{V(\mathbf Y)\le e^{C_{1}}d^{s_0}\}$, which has
probability at least $1-d^{-s_0}$, we have
$\log V(\mathbf Y)\le C_{1}+s_0\log d\le(C_{1}+1)s_0\log d$, so
\eqref{eq:count-pointwise} gives
\[
c_\kappa(\log d)\,\mathbb E_{\widetilde Q}[N_z]
\le
\left(1+C_{1}+C_{4}\right)s_0\log d+\Delta_{\rm opt}(\mathbf Y),
\]
which is \eqref{eq:model-size} because $c_\kappa=(\kappa-1)/2$.
\end{proof}

\subsection{Proof of Theorem~\ref{thm:main}}\label{app:mean-rate}

\begin{proof}
\emph{Step 1.}
Fix $\boldsymbol\beta_0$. By \eqref{eq:marginal},
\begin{equation}\label{eq:vb-moments}
\mathbb E_{\widetilde Q}[\beta_j]=\gamma_j\xi_j=\bar\beta_j,
\qquad
\mathbb E_{\widetilde Q}[\beta_j^2]=\gamma_j(\xi_j^2+\sigma_j^2),
\qquad
\mathbb E_{\widetilde Q}[N_z]=\sum_{j=1}^d\gamma_j.
\end{equation}
By Jensen's inequality,
\begin{equation}\label{eq:mean-jensen}
\|\bar{\boldsymbol\beta}-\boldsymbol\beta_0\|_2^2
\le
\mathbb E_{\widetilde Q}\left[\|\boldsymbol\beta-\boldsymbol\beta_0\|_2^2\right].
\end{equation}

\emph{Step 2.}
We define a high-probability event $\mathcal G_n$ and reduce the
theorem to a deterministic second-moment bound on it.
Define the model-size cutoff and the good event
\[
K_\star:=\left\lceil(L_\star-1)s_0\right\rceil,
\qquad
\mathcal G_n
=\mathcal T_n\cap\mathcal N_n\cap\mathcal A_n,
\]
where $\mathcal A_n$ is defined in \eqref{eq:rn} and $\mathcal N_n$ is the event in
\eqref{eq:model-size}, so that
$\mathbb P_{\boldsymbol\beta_0}(\mathcal N_n^c)\le d^{-s_0}$ by
Lemma~\ref{lem:model-size}.
Since
$K_\star\le(L_\star-1)s_0+1\le L_\star s_0$, we have
$K_\star\le\lfloor L_\star s_0\rfloor$. On $\mathcal G_n$, the definitions of
$\mathcal N_n$, $\mathcal A_n$, and $L_\star$ give
\begin{equation}\label{eq:good-model-size}
\mathbb E_{\widetilde Q}[N_z]
\le\frac{2\,(1+C_{1}+C_{4}+C_{\rm opt})}{\kappa-1}\,s_0
=\frac{L_\star-1}{2}\,s_0\le\frac{K_\star}{2}.
\end{equation}
By Lemmas~\ref{lem:noise} and \ref{lem:model-size},
\begin{equation}\label{eq:good-event}
\mathbb{P}_{\boldsymbol\beta_0}(\mathcal A_n\setminus\mathcal{G}_n)
\le \mathbb{P}_{\boldsymbol\beta_0}(\mathcal{T}_n^c)
+\mathbb{P}_{\boldsymbol\beta_0}(\mathcal{N}_n^c)
\le\frac2d+\frac1d
=\frac3d.
\end{equation}

Let
$\mathcal F_n=\{\mathbb E_{\widetilde Q}[\|\boldsymbol\beta-\boldsymbol\beta_0\|_2^2]>M_\star^2r_n^2\}$,
so that \eqref{eq:main-second-moment} asserts
$\mathbb P_{\boldsymbol\beta_0}(\mathcal F_n\cap\mathcal A_n)\le3/d$. Since
$\mathbb P_{\boldsymbol\beta_0}(\mathcal F_n\cap\mathcal A_n)
\le\mathbb P_{\boldsymbol\beta_0}(\mathcal F_n\cap\mathcal G_n)
+\mathbb P_{\boldsymbol\beta_0}(\mathcal A_n\setminus\mathcal G_n)$, by
\eqref{eq:good-event} it suffices to show that,
for every $\mathbf Y\in\mathcal G_n$,
\begin{equation}\label{eq:second-moment-target}
\mathbb E_{\widetilde Q}\left[\|\boldsymbol\beta-\boldsymbol\beta_0\|_2^2\right]
\le M_\star^2r_n^2.
\end{equation}

\emph{Step 3.}
We compare the ELBO of $\widetilde Q$ with that of the oracle $Q^\star$ of
Lemma~\ref{lem:oracle}, which bounds the prediction error of $\widetilde Q$ by a
noise term and $\mathcal O(s_0\log d)$.
Fix $\mathbf Y\in\mathcal G_n$. Taking the expectation of
\eqref{eq:loglik-ratio} under $\widetilde Q$ in \eqref{eq:elbo} yields
\begin{equation}\label{eq:elbo-expansion}
\begin{aligned}
\operatorname{ELBO}(\widetilde Q)
&=\log p(\mathbf Y\mid\boldsymbol\beta_0)
+\boldsymbol\varepsilon^\top\mathbf X
(\bar{\boldsymbol\beta}-\boldsymbol\beta_0)-\frac12\mathbb E_{\widetilde Q}
\left[\|\mathbf X(\boldsymbol\beta-\boldsymbol\beta_0)\|_2^2\right]
-\operatorname{KL}(\widetilde Q\parallel\Pi).
\end{aligned}
\end{equation}
Since
\[
\operatorname{ELBO}(\widetilde Q)
\ge\operatorname{ELBO}(Q^\star)
-\Delta_{\rm opt}(\mathbf Y),
\]
applying \eqref{eq:elbo-expansion} to both distributions and
using $\mathbb E_{Q^\star}[\boldsymbol\beta]=\boldsymbol\beta_0$ and
\eqref{eq:oracle-objective} gives
\begin{equation}\label{eq:elbo-comparison}
\begin{aligned}
&\frac12\mathbb E_{\widetilde Q}
\left[\|\mathbf X(\boldsymbol\beta-\boldsymbol\beta_0)\|_2^2\right]
+\operatorname{KL}(\widetilde Q\parallel\Pi)\le
\boldsymbol\varepsilon^\top\mathbf X
(\bar{\boldsymbol\beta}-\boldsymbol\beta_0)
+C_{4}s_0\log d+\Delta_{\rm opt}(\mathbf Y).
\end{aligned}
\end{equation}

\emph{Step 4.}
We bound the noise term in \eqref{eq:elbo-comparison} by the square
root of the second moment, using the model-size control on
$\mathcal G_n$.
We split the \(\ell_1\)-error into active and inactive coordinates:
\[
    \|\bar{\boldsymbol\beta}-\boldsymbol\beta_0\|_1
    =
    \sum_{j\in S_0}|\bar\beta_j-\beta_{0,j}|
    +
    \sum_{j\notin S_0}|\bar\beta_j|.
\]
For the active part, Jensen's and the Cauchy--Schwarz inequalities give
\[
    \sum_{j\in S_0}|\bar\beta_j-\beta_{0,j}|
    \le
    \sqrt{s_0}
    \left(\sum_{j\in S_0}\mathbb E_{\widetilde Q}[(\beta_j-\beta_{0,j})^2]\right)^{1/2}.
\]
For the inactive part, since $\bar\beta_j=\mathbb E_{\widetilde Q}[z_j\beta_j]$,
the Cauchy--Schwarz inequality gives
\(|\bar\beta_j|\le\sqrt{\gamma_j\mathbb E_{\widetilde Q}[\beta_j^2]}\), and
applying it once more gives
\[
    \sum_{j\notin S_0}|\bar\beta_j|
    \le
    \left(\sum_{j\notin S_0}\gamma_j\right)^{1/2}
    \left(\sum_{j\notin S_0}\mathbb E_{\widetilde Q}[\beta_j^2]\right)^{1/2}
    \le
    \bigl(\mathbb E_{\widetilde Q}[N_z]\bigr)^{1/2}
    \left(\sum_{j\notin S_0}\mathbb E_{\widetilde Q}[\beta_j^2]\right)^{1/2}.
\]
The Cauchy--Schwarz inequality then gives
\begin{equation}\label{eq:mean-l1}
\begin{aligned}
\|\bar{\boldsymbol\beta}-\boldsymbol\beta_0\|_1
&\le
\sqrt{s_0}
\left(\sum_{j\in S_0}
\mathbb E_{\widetilde Q}[(\beta_j-\beta_{0,j})^2]\right)^{1/2}
+
\bigl(\mathbb E_{\widetilde Q}[N_z]\bigr)^{1/2}
\left(\sum_{j\notin S_0}\mathbb E_{\widetilde Q}[\beta_j^2]\right)^{1/2}\\
&\le
\sqrt{s_0+\mathbb E_{\widetilde Q}[N_z]}\,
\left(\mathbb E_{\widetilde Q}
\left[\|\boldsymbol\beta-\boldsymbol\beta_0\|_2^2\right]\right)^{1/2}.
\end{aligned}
\end{equation}
On $\mathcal T_n$, H\"older's inequality therefore yields
\begin{equation}\label{eq:noise-term}
\begin{aligned}
\left|\boldsymbol\varepsilon^\top\mathbf X
(\bar{\boldsymbol\beta}-\boldsymbol\beta_0)\right|
&\le
\|\mathbf X^\top\boldsymbol\varepsilon\|_\infty
\|\bar{\boldsymbol\beta}-\boldsymbol\beta_0\|_1 \le
2\sqrt n
\sqrt{(s_0+\mathbb E_{\widetilde Q}[N_z])\log d}\,
\left(\mathbb E_{\widetilde Q}
\left[\|\boldsymbol\beta-\boldsymbol\beta_0\|_2^2\right]\right)^{1/2}.
\end{aligned}
\end{equation}

\emph{Step 5.}
We obtain a lower bound for the expected prediction error
in \eqref{eq:elbo-comparison} in terms of the second moment, using
sparse identifiability on configurations with at most $K_\star$ active
coordinates.
On $\{N_z\le K_\star\}$, the vector
$\boldsymbol\beta-\boldsymbol\beta_0$ has at most $\lfloor L_\star s_0\rfloor+s_0$
nonzero coordinates, so Assumption~\ref{ass:design} gives
\begin{equation}\label{eq:sparse-moment}
\begin{aligned}
\mathbb E_{\widetilde Q}
\left[\|\mathbf X(\boldsymbol\beta-\boldsymbol\beta_0)\|_2^2\right]
&\ge
n\sigma_{\mathbf X,L_\star}(s_0)^2
\sum_{j=1}^d
\mathbb E_{\widetilde Q}\left[
(\beta_j-\beta_{0,j})^2
\mathbbm{1}_{\{N_z\le K_\star\}}\right].
\end{aligned}
\end{equation}
Let $N_{-j}=\sum_{k\ne j}z_k$. Since
$\{N_{-j}<K_\star\}\subseteq\{N_z\le K_\star\}$ and $N_{-j}$ is independent
of $\beta_j$ under $\widetilde Q$, Markov's inequality yields
\begin{align*}
\mathbb E_{\widetilde Q}\left[
(\beta_j-\beta_{0,j})^2
\mathbbm{1}_{\{N_z\le K_\star\}}\right]
&\ge
\mathbb E_{\widetilde Q}[(\beta_j-\beta_{0,j})^2]\,
\widetilde Q(N_{-j}<K_\star)\\
&\ge
\mathbb E_{\widetilde Q}[(\beta_j-\beta_{0,j})^2]
\left(1-\frac{\mathbb E_{\widetilde Q}[N_{-j}]}{K_\star}\right)\\
&\ge
\frac12\mathbb E_{\widetilde Q}[(\beta_j-\beta_{0,j})^2],
\end{align*}
where the last inequality uses \eqref{eq:good-model-size}.
Summing over $j$ in \eqref{eq:sparse-moment} gives
\begin{equation}\label{eq:full-moment}
\mathbb E_{\widetilde Q}
\left[\|\mathbf X(\boldsymbol\beta-\boldsymbol\beta_0)\|_2^2\right]
\ge
\frac{n\sigma_{\mathbf X,L_\star}(s_0)^2}{2}
\mathbb E_{\widetilde Q}\left[\|\boldsymbol\beta-\boldsymbol\beta_0\|_2^2\right],
\qquad \mathbf Y\in\mathcal G_n.
\end{equation}

\emph{Step 6.}
We combine Steps~3--5 into a quadratic inequality for the second
moment and solve it.
By \eqref{eq:elbo-comparison}, \eqref{eq:noise-term},
\eqref{eq:full-moment}, and $\operatorname{KL}(\widetilde Q\parallel\Pi)\ge0$, on
$\mathcal G_n$
\begin{equation}\label{eq:quadratic-bound}
\begin{aligned}
&\frac{n\sigma_{\mathbf X,L_\star}(s_0)^2}{4}
\mathbb E_{\widetilde Q}\left[\|\boldsymbol\beta-\boldsymbol\beta_0\|_2^2\right]\\
&\quad\le
2\sqrt n
\sqrt{(s_0+\mathbb E_{\widetilde Q}[N_z])\log d}\,
\left(\mathbb E_{\widetilde Q}
\left[\|\boldsymbol\beta-\boldsymbol\beta_0\|_2^2\right]\right)^{1/2}
+C_{4}s_0\log d+\Delta_{\rm opt}(\mathbf Y).
\end{aligned}
\end{equation}
The first term on the right is at most
\[
\frac{n\sigma_{\mathbf X,L_\star}(s_0)^2}{8}
\mathbb E_{\widetilde Q}\left[\|\boldsymbol\beta-\boldsymbol\beta_0\|_2^2\right]
+\frac{8(s_0+\mathbb E_{\widetilde Q}[N_z])\log d}{\sigma_{\mathbf X,L_\star}(s_0)^2},
\]
so
\begin{equation}\label{eq:second-moment}
\begin{aligned}
\mathbb E_{\widetilde Q}\left[\|\boldsymbol\beta-\boldsymbol\beta_0\|_2^2\right]
&\le
\frac{64(s_0+\mathbb E_{\widetilde Q}[N_z])\log d}
{n\sigma_{\mathbf X,L_\star}(s_0)^4}
+
\frac{8C_{4}s_0\log d+8\Delta_{\rm opt}(\mathbf Y)}
{n\sigma_{\mathbf X,L_\star}(s_0)^2},
\qquad \mathbf Y\in\mathcal G_n.
\end{aligned}
\end{equation}
On $\mathcal G_n$,
$s_0+\mathbb E_{\widetilde Q}[N_z]\le\frac12(L_\star+1)s_0$ by
\eqref{eq:good-model-size} and
$\Delta_{\rm opt}(\mathbf Y)\le C_{\rm opt}s_0\log d$; with
$\sigma_{\mathbf X,L_\star}(s_0)\ge C_{3}$ (Remark~\ref{rem:design}),
\eqref{eq:second-moment} gives, for every $\mathbf Y\in\mathcal G_n$,
\begin{equation}\label{eq:second-moment-final}
\mathbb E_{\widetilde Q}\left[\|\boldsymbol\beta-\boldsymbol\beta_0\|_2^2\right]
\le
\left\{\frac{32(L_\star+1)}{C_{3}^2}
+8\left(C_{4}+C_{\rm opt}\right)\right\}
r_n^2
=M_\star^2r_n^2.
\end{equation}
This is \eqref{eq:second-moment-target}, so
$\mathcal F_n\cap\mathcal G_n=\varnothing$ and
$\mathbb P_{\boldsymbol\beta_0}(\mathcal F_n\cap\mathcal A_n)
\le\mathbb P_{\boldsymbol\beta_0}(\mathcal A_n\setminus\mathcal G_n)
\le 3/d$. This proves \eqref{eq:main-second-moment}.

\emph{Parts (a) and (b).}
For every $\mathbf Y\in\mathcal G_n$, Markov's inequality under $\widetilde Q$
and \eqref{eq:second-moment-final} give, for every $M>0$,
\[
\widetilde Q\bigl(\|\boldsymbol{\beta}-\boldsymbol{\beta}_0\|_2>Mr_n\bigr)
\le
\frac{1}{M^2r_n^2}\,
\mathbb E_{\widetilde Q}\left[\|\boldsymbol\beta-\boldsymbol\beta_0\|_2^2\right]
\le\frac{M_\star^2}{M^2},
\]
and \eqref{eq:mean-jensen} gives
$\|\bar{\boldsymbol\beta}-\boldsymbol\beta_0\|_2\le M_\star r_n$. Hence both
statements hold on $\mathcal A_n$ outside $\mathcal A_n\setminus\mathcal G_n$,
whose probability is at most $3/d$ by \eqref{eq:good-event}.
\end{proof}

\subsection{Proof of Theorem~\ref{thm:support}}\label{app:support}

The proof rests on the following deterministic inequality.

\begin{proposition}
\label{lem:selection-error}
Let $\boldsymbol{\beta}_0 \in \mathbb{R}^d$ be the true parameter vector with support $S_0 = \operatorname{supp}(\boldsymbol{\beta}_0)$ and cardinality $s_0 \ge 1$, and define
\[
\beta_{0,\min}=\min_{j\in S_0}|\beta_{0,j}|.
\]
For any vector $\bar{\boldsymbol\beta}\in\mathbb R^d$ and
$0<t_n<\beta_{0,\min}$, the thresholded set
$S_t(\bar{\boldsymbol\beta})=\{j:|\bar\beta_j|\ge t_n\}$ satisfies
\[
1-F_1(S_t(\bar{\boldsymbol{\beta}}),S_0)
\le
\min\left\{1,
\frac{\|\bar{\boldsymbol{\beta}}-\boldsymbol{\beta}_0\|_2^2}
{s_0\min\{t_n,\beta_{0,\min}-t_n\}^2}
\right\}.
\]
\end{proposition}

\begin{proof}
Write $S=S_t(\bar{\boldsymbol{\beta}})$. Since $|S|=\TP+\FP$ and $s_0=\TP+\FN$,
\[
1-F_1(S,S_0)=\frac{\FP+\FN}{s_0+|S|}
\le\frac{\FP+\FN}{s_0}.
\]
For every $j\in S\setminus S_0$, we have $\beta_{0,j}=0$ and therefore
\[
|\bar\beta_j-\beta_{0,j}|=|\bar\beta_j|\ge t_n.
\]
For every $j\in S_0\setminus S$, $|\bar\beta_j|<t_n$, so the reverse triangle inequality gives
\[
|\bar\beta_j-\beta_{0,j}|
\ge |\beta_{0,j}|-|\bar\beta_j|
>\beta_{0,\min}-t_n>0.
\]
Because $S\setminus S_0$ and $S_0\setminus S$ are disjoint,
\[
\min\{t_n,\beta_{0,\min}-t_n\}^2(\FP+\FN)
\le
\|\bar{\boldsymbol{\beta}}-\boldsymbol{\beta}_0\|_2^2.
\]
Combining the preceding inequalities with $1-F_1(S,S_0)\le1$ proves the claim.
\end{proof}

\begin{proof}[Proof of Theorem~\ref{thm:support}]
Fix $\boldsymbol\beta_0$ with $\beta_{0,\min}\ge\beta_{\min}$. Then
$\beta_{0,\min}\ge\beta_{\min}>t_n$, so Proposition~\ref{lem:selection-error}
applies, and $\beta_{0,\min}-t_n\ge\beta_{\min}-t_n$ gives
\[
1-F_1(S_t(\bar{\boldsymbol\beta}),S_0)
\le\frac{\|\bar{\boldsymbol\beta}-\boldsymbol\beta_0\|_2^2}
{s_0\min\{t_n,\beta_{0,\min}-t_n\}^2}
\le\frac{\|\bar{\boldsymbol\beta}-\boldsymbol\beta_0\|_2^2}
{s_0\min\{t_n,\beta_{\min}-t_n\}^2}.
\]
Consequently,
\begin{align*}
&\left\{F_1(S_t(\bar{\boldsymbol\beta}),S_0)
<1-\frac{M_\star^2\log d}
{n\sigma_{\mathbf X,L_\star}(s_0)^2
\min\{t_n,\beta_{\min}-t_n\}^2}\right\}\subseteq
\left\{\|\bar{\boldsymbol\beta}-\boldsymbol\beta_0\|_2
>M_\star r_n\right\}.
\end{align*}
Intersecting both events with $\mathcal A_n$ and applying
Theorem~\ref{thm:main}(b) proves the theorem.
\end{proof}

\section{Additional Numerical Results}\label{app:tables}

This appendix collects the tables of Section~\ref{sec:experiments}, where the
simulation design is described.
Tables~\ref{tab:sample-size}--\ref{tab:correlation} report the numerical values
underlying Figures~\ref{fig:sweep_n}--\ref{fig:error_rho} as mean $\pm$ SD
over $500$ replications,
Table~\ref{tab:runtime} reports the computing times of Figure~\ref{fig:runtime}, and Table~\ref{tab:flat-prior}
compares the calibrated and non-informative priors.

\begin{table}[H]
\centering
\footnotesize
\setlength{\tabcolsep}{5pt}
\setlength{\aboverulesep}{0.2ex}\setlength{\belowrulesep}{0.35ex}
\renewcommand{\arraystretch}{0.9}
\caption{Support recovery as the sample size $n$ varies.}
\label{tab:sample-size}
\begin{tabular}{ll*{4}{r@{${}\pm{}$}l}}
\toprule
$n$ & Method & \multicolumn{2}{c}{TP} & \multicolumn{2}{c}{FP} & \multicolumn{2}{c}{FN} & \multicolumn{2}{c}{$F_1$} \\
\midrule
\multirow{4}{*}{60}
& Activation-VB & 2.23 & 1.70 & 6.05 & 5.37 & 7.77 & 1.70 & 0.269 & 0.218 \\
& RS-VB & 2.34 & 1.76 & 5.85 & 5.29 & 7.66 & 1.76 & 0.282 & 0.223 \\
& Lasso-CV ($\lambda_{\min}$) & 5.92 & 2.10 & 33.01 & 15.41 & 4.08 & 2.10 & 0.251 & 0.093 \\
& Lasso-CV ($\lambda_{\mathrm{1se}}$) & 4.32 & 2.45 & 10.95 & 11.19 & 5.68 & 2.45 & 0.333 & 0.156 \\
\midrule
\multirow{4}{*}{80}
& Activation-VB & 3.94 & 2.23 & 4.63 & 6.34 & 6.06 & 2.23 & 0.461 & 0.269 \\
& RS-VB & 4.25 & 2.42 & 4.23 & 5.93 & 5.75 & 2.42 & 0.492 & 0.280 \\
& Lasso-CV ($\lambda_{\min}$) & 7.71 & 1.93 & 41.11 & 19.21 & 2.29 & 1.93 & 0.283 & 0.089 \\
& Lasso-CV ($\lambda_{\mathrm{1se}}$) & 6.19 & 2.72 & 14.84 & 13.39 & 3.81 & 2.72 & 0.408 & 0.158 \\
\midrule
\multirow{4}{*}{100}
& Activation-VB & 6.45 & 2.48 & 1.86 & 5.36 & 3.55 & 2.48 & 0.724 & 0.253 \\
& RS-VB & 6.64 & 2.52 & 1.91 & 5.45 & 3.36 & 2.52 & 0.735 & 0.254 \\
& Lasso-CV ($\lambda_{\min}$) & 9.11 & 1.37 & 47.92 & 20.01 & 0.89 & 1.37 & 0.293 & 0.084 \\
& Lasso-CV ($\lambda_{\mathrm{1se}}$) & 7.89 & 2.28 & 17.38 & 13.35 & 2.11 & 2.28 & 0.474 & 0.139 \\
\midrule
\multirow{4}{*}{125}
& Activation-VB & 8.07 & 1.89 & 0.39 & 2.31 & 1.93 & 1.89 & 0.870 & 0.158 \\
& RS-VB & 8.46 & 1.77 & 0.37 & 2.29 & 1.54 & 1.77 & 0.896 & 0.148 \\
& Lasso-CV ($\lambda_{\min}$) & 9.79 & 0.48 & 53.56 & 21.72 & 0.21 & 0.48 & 0.290 & 0.084 \\
& Lasso-CV ($\lambda_{\mathrm{1se}}$) & 9.27 & 1.26 & 19.61 & 12.99 & 0.73 & 1.26 & 0.516 & 0.136 \\
\midrule
\multirow{4}{*}{150}
& Activation-VB & 9.33 & 1.09 & 0.04 & 0.35 & 0.67 & 1.09 & 0.960 & 0.073 \\
& RS-VB & 9.51 & 0.94 & 0.05 & 0.36 & 0.49 & 0.94 & 0.970 & 0.065 \\
& Lasso-CV ($\lambda_{\min}$) & 9.97 & 0.18 & 55.36 & 22.97 & 0.03 & 0.18 & 0.288 & 0.083 \\
& Lasso-CV ($\lambda_{\mathrm{1se}}$) & 9.86 & 0.45 & 18.46 & 11.26 & 0.14 & 0.45 & 0.552 & 0.137 \\
\midrule
\multirow{4}{*}{200}
& Activation-VB & 9.93 & 0.30 & 0.01 & 0.09 & 0.07 & 0.30 & 0.996 & 0.017 \\
& RS-VB & 9.97 & 0.18 & 0.01 & 0.10 & 0.03 & 0.18 & 0.998 & 0.011 \\
& Lasso-CV ($\lambda_{\min}$) & 10.00 & 0.00 & 54.27 & 25.08 & 0.00 & 0.00 & 0.297 & 0.088 \\
& Lasso-CV ($\lambda_{\mathrm{1se}}$) & 9.99 & 0.08 & 15.92 & 11.05 & 0.01 & 0.08 & 0.598 & 0.146 \\
\midrule
\multirow{4}{*}{300}
& Activation-VB & 10.00 & 0.00 & 0.01 & 0.08 & 0.00 & 0.00 & 1.000 & 0.004 \\
& RS-VB & 10.00 & 0.00 & 0.01 & 0.10 & 0.00 & 0.00 & 1.000 & 0.005 \\
& Lasso-CV ($\lambda_{\min}$) & 10.00 & 0.00 & 52.20 & 25.64 & 0.00 & 0.00 & 0.308 & 0.098 \\
& Lasso-CV ($\lambda_{\mathrm{1se}}$) & 10.00 & 0.00 & 11.74 & 9.08 & 0.00 & 0.00 & 0.670 & 0.149 \\
\bottomrule
\end{tabular}
\end{table}

\begin{table}[H]
\centering
\footnotesize
\setlength{\tabcolsep}{5pt}
\setlength{\aboverulesep}{0.2ex}\setlength{\belowrulesep}{0.35ex}
\renewcommand{\arraystretch}{0.9}
\caption{Support recovery as the signal strength $\beta_{\min}$ varies.}
\label{tab:signal}
\begin{tabular}{ll*{4}{r@{${}\pm{}$}l}}
\toprule
$\beta_{\min}$ & Method & \multicolumn{2}{c}{TP} & \multicolumn{2}{c}{FP} & \multicolumn{2}{c}{FN} & \multicolumn{2}{c}{$F_1$} \\
\midrule
\multirow{4}{*}{0.15}
& Activation-VB & 2.88 & 2.01 & 0.03 & 0.17 & 7.12 & 2.01 & 0.409 & 0.245 \\
& RS-VB & 3.05 & 2.05 & 0.05 & 0.21 & 6.95 & 2.05 & 0.428 & 0.246 \\
& Lasso-CV ($\lambda_{\min}$) & 5.94 & 2.55 & 33.39 & 28.41 & 4.06 & 2.55 & 0.269 & 0.117 \\
& Lasso-CV ($\lambda_{\mathrm{1se}}$) & 3.95 & 2.85 & 5.27 & 10.82 & 6.05 & 2.85 & 0.377 & 0.229 \\
\midrule
\multirow{4}{*}{0.20}
& Activation-VB & 3.56 & 2.35 & 0.06 & 0.26 & 6.44 & 2.35 & 0.478 & 0.264 \\
& RS-VB & 3.74 & 2.38 & 0.10 & 0.31 & 6.26 & 2.38 & 0.497 & 0.261 \\
& Lasso-CV ($\lambda_{\min}$) & 7.35 & 2.29 & 37.85 & 27.72 & 2.65 & 2.29 & 0.298 & 0.110 \\
& Lasso-CV ($\lambda_{\mathrm{1se}}$) & 5.05 & 2.98 & 6.34 & 9.67 & 4.95 & 2.98 & 0.450 & 0.223 \\
\midrule
\multirow{4}{*}{0.25}
& Activation-VB & 4.91 & 2.28 & 0.03 & 0.18 & 5.09 & 2.28 & 0.625 & 0.220 \\
& RS-VB & 5.14 & 2.24 & 0.06 & 0.24 & 4.86 & 2.24 & 0.647 & 0.211 \\
& Lasso-CV ($\lambda_{\min}$) & 8.78 & 1.47 & 45.85 & 28.15 & 1.22 & 1.47 & 0.310 & 0.109 \\
& Lasso-CV ($\lambda_{\mathrm{1se}}$) & 7.03 & 2.64 & 9.74 & 11.48 & 2.97 & 2.64 & 0.541 & 0.181 \\
\midrule
\multirow{4}{*}{0.30}
& Activation-VB & 6.04 & 2.16 & 0.08 & 0.28 & 3.96 & 2.16 & 0.726 & 0.185 \\
& RS-VB & 6.36 & 2.08 & 0.11 & 0.34 & 3.64 & 2.08 & 0.752 & 0.173 \\
& Lasso-CV ($\lambda_{\min}$) & 9.61 & 0.77 & 51.20 & 27.01 & 0.39 & 0.77 & 0.304 & 0.097 \\
& Lasso-CV ($\lambda_{\mathrm{1se}}$) & 8.73 & 1.69 & 12.37 & 10.81 & 1.27 & 1.69 & 0.598 & 0.145 \\
\midrule
\multirow{4}{*}{0.35}
& Activation-VB & 7.63 & 1.67 & 0.04 & 0.21 & 2.37 & 1.67 & 0.853 & 0.119 \\
& RS-VB & 8.00 & 1.55 & 0.04 & 0.22 & 2.00 & 1.55 & 0.878 & 0.107 \\
& Lasso-CV ($\lambda_{\min}$) & 9.89 & 0.37 & 51.16 & 23.80 & 0.11 & 0.37 & 0.307 & 0.094 \\
& Lasso-CV ($\lambda_{\mathrm{1se}}$) & 9.51 & 0.86 & 13.78 & 9.53 & 0.49 & 0.86 & 0.608 & 0.138 \\
\midrule
\multirow{4}{*}{0.40}
& Activation-VB & 8.87 & 1.27 & 0.03 & 0.16 & 1.13 & 1.27 & 0.933 & 0.081 \\
& RS-VB & 9.15 & 1.07 & 0.03 & 0.17 & 0.85 & 1.07 & 0.951 & 0.066 \\
& Lasso-CV ($\lambda_{\min}$) & 9.97 & 0.17 & 53.26 & 25.31 & 0.03 & 0.17 & 0.301 & 0.090 \\
& Lasso-CV ($\lambda_{\mathrm{1se}}$) & 9.86 & 0.39 & 14.99 & 10.13 & 0.14 & 0.39 & 0.604 & 0.141 \\
\midrule
\multirow{4}{*}{0.50}
& Activation-VB & 9.93 & 0.30 & 0.01 & 0.09 & 0.07 & 0.30 & 0.996 & 0.017 \\
& RS-VB & 9.97 & 0.18 & 0.01 & 0.10 & 0.03 & 0.18 & 0.998 & 0.011 \\
& Lasso-CV ($\lambda_{\min}$) & 10.00 & 0.00 & 54.27 & 25.08 & 0.00 & 0.00 & 0.297 & 0.088 \\
& Lasso-CV ($\lambda_{\mathrm{1se}}$) & 9.99 & 0.08 & 15.92 & 11.05 & 0.01 & 0.08 & 0.598 & 0.146 \\
\bottomrule
\end{tabular}
\end{table}

\begin{table}[H]
\centering
\footnotesize
\setlength{\tabcolsep}{5pt}
\setlength{\aboverulesep}{0.2ex}\setlength{\belowrulesep}{0.35ex}
\renewcommand{\arraystretch}{0.9}
\caption{Support recovery as the sparsity $s_0$ varies.}
\label{tab:sparsity}
\begin{tabular}{ll*{4}{r@{${}\pm{}$}l}}
\toprule
$s_0$ & Method & \multicolumn{2}{c}{TP} & \multicolumn{2}{c}{FP} & \multicolumn{2}{c}{FN} & \multicolumn{2}{c}{$F_1$} \\
\midrule
\multirow{4}{*}{5}
& Activation-VB & 4.99 & 0.12 & 0.01 & 0.10 & 0.01 & 0.12 & 0.998 & 0.016 \\
& RS-VB & 4.99 & 0.08 & 0.01 & 0.12 & 0.01 & 0.08 & 0.998 & 0.014 \\
& Lasso-CV ($\lambda_{\min}$) & 5.00 & 0.00 & 34.72 & 26.14 & 0.00 & 0.00 & 0.290 & 0.142 \\
& Lasso-CV ($\lambda_{\mathrm{1se}}$) & 4.99 & 0.09 & 5.67 & 8.01 & 0.01 & 0.09 & 0.730 & 0.212 \\
\midrule
\multirow{4}{*}{10}
& Activation-VB & 9.93 & 0.30 & 0.01 & 0.09 & 0.07 & 0.30 & 0.996 & 0.017 \\
& RS-VB & 9.97 & 0.18 & 0.01 & 0.10 & 0.03 & 0.18 & 0.998 & 0.011 \\
& Lasso-CV ($\lambda_{\min}$) & 10.00 & 0.00 & 54.27 & 25.08 & 0.00 & 0.00 & 0.297 & 0.088 \\
& Lasso-CV ($\lambda_{\mathrm{1se}}$) & 9.99 & 0.08 & 15.92 & 11.05 & 0.01 & 0.08 & 0.598 & 0.146 \\
\midrule
\multirow{4}{*}{20}
& Activation-VB & 19.47 & 1.76 & 0.75 & 5.97 & 0.53 & 1.76 & 0.978 & 0.099 \\
& RS-VB & 19.59 & 1.71 & 0.75 & 6.06 & 0.41 & 1.71 & 0.981 & 0.100 \\
& Lasso-CV ($\lambda_{\min}$) & 19.99 & 0.09 & 87.68 & 24.15 & 0.01 & 0.09 & 0.324 & 0.059 \\
& Lasso-CV ($\lambda_{\mathrm{1se}}$) & 19.92 & 0.39 & 43.31 & 15.60 & 0.08 & 0.39 & 0.494 & 0.087 \\
\midrule
\multirow{4}{*}{30}
& Activation-VB & 21.20 & 8.37 & 17.48 & 25.79 & 8.80 & 8.37 & 0.692 & 0.329 \\
& RS-VB & 22.88 & 8.47 & 15.35 & 25.29 & 7.12 & 8.47 & 0.744 & 0.330 \\
& Lasso-CV ($\lambda_{\min}$) & 29.59 & 1.00 & 111.91 & 22.25 & 0.41 & 1.00 & 0.351 & 0.045 \\
& Lasso-CV ($\lambda_{\mathrm{1se}}$) & 28.69 & 2.32 & 63.48 & 18.94 & 1.31 & 2.32 & 0.479 & 0.062 \\
\midrule
\multirow{4}{*}{40}
& Activation-VB & 14.21 & 6.05 & 45.81 & 27.56 & 25.79 & 6.05 & 0.316 & 0.190 \\
& RS-VB & 15.68 & 6.70 & 43.50 & 27.71 & 24.32 & 6.70 & 0.352 & 0.209 \\
& Lasso-CV ($\lambda_{\min}$) & 37.20 & 2.83 & 118.59 & 21.00 & 2.80 & 2.83 & 0.384 & 0.042 \\
& Lasso-CV ($\lambda_{\mathrm{1se}}$) & 34.30 & 5.12 & 68.47 & 19.81 & 5.70 & 5.12 & 0.484 & 0.053 \\
\midrule
\multirow{4}{*}{50}
& Activation-VB & 13.26 & 3.67 & 62.69 & 24.37 & 36.74 & 3.67 & 0.221 & 0.085 \\
& RS-VB & 13.66 & 3.80 & 61.69 & 24.11 & 36.34 & 3.80 & 0.229 & 0.090 \\
& Lasso-CV ($\lambda_{\min}$) & 41.82 & 4.33 & 119.73 & 22.70 & 8.18 & 4.33 & 0.399 & 0.044 \\
& Lasso-CV ($\lambda_{\mathrm{1se}}$) & 36.29 & 7.06 & 66.00 & 23.21 & 13.71 & 7.06 & 0.477 & 0.056 \\
\bottomrule
\end{tabular}
\end{table}

\begin{table}[H]
\centering
\footnotesize
\setlength{\tabcolsep}{5pt}
\setlength{\aboverulesep}{0.2ex}\setlength{\belowrulesep}{0.35ex}
\renewcommand{\arraystretch}{0.9}
\caption{Support recovery as the correlation $\rho$ of the AR(1) design matrix varies.}
\label{tab:correlation}
\begin{tabular}{ll*{4}{r@{${}\pm{}$}l}}
\toprule
$\rho$ & Method & \multicolumn{2}{c}{TP} & \multicolumn{2}{c}{FP} & \multicolumn{2}{c}{FN} & \multicolumn{2}{c}{$F_1$} \\
\midrule
\multirow{4}{*}{0}
& Activation-VB & 9.93 & 0.30 & 0.01 & 0.09 & 0.07 & 0.30 & 0.996 & 0.017 \\
& RS-VB & 9.97 & 0.18 & 0.01 & 0.10 & 0.03 & 0.18 & 0.998 & 0.011 \\
& Lasso-CV ($\lambda_{\min}$) & 10.00 & 0.00 & 54.27 & 25.08 & 0.00 & 0.00 & 0.297 & 0.088 \\
& Lasso-CV ($\lambda_{\mathrm{1se}}$) & 9.99 & 0.08 & 15.92 & 11.05 & 0.01 & 0.08 & 0.598 & 0.146 \\
\midrule
\multirow{4}{*}{0.3}
& Activation-VB & 9.93 & 0.32 & 0.00 & 0.06 & 0.07 & 0.32 & 0.996 & 0.019 \\
& RS-VB & 9.97 & 0.19 & 0.01 & 0.09 & 0.03 & 0.19 & 0.998 & 0.012 \\
& Lasso-CV ($\lambda_{\min}$) & 10.00 & 0.00 & 54.67 & 25.30 & 0.00 & 0.00 & 0.295 & 0.087 \\
& Lasso-CV ($\lambda_{\mathrm{1se}}$) & 9.99 & 0.13 & 16.47 & 10.96 & 0.01 & 0.13 & 0.588 & 0.143 \\
\midrule
\multirow{4}{*}{0.5}
& Activation-VB & 9.86 & 0.44 & 0.06 & 0.25 & 0.14 & 0.44 & 0.990 & 0.033 \\
& RS-VB & 9.90 & 0.36 & 0.05 & 0.22 & 0.10 & 0.36 & 0.992 & 0.027 \\
& Lasso-CV ($\lambda_{\min}$) & 9.99 & 0.08 & 53.01 & 22.78 & 0.01 & 0.08 & 0.298 & 0.087 \\
& Lasso-CV ($\lambda_{\mathrm{1se}}$) & 9.98 & 0.18 & 17.34 & 11.41 & 0.02 & 0.18 & 0.572 & 0.136 \\
\midrule
\multirow{4}{*}{0.7}
& Activation-VB & 8.90 & 1.22 & 0.92 & 1.07 & 1.10 & 1.22 & 0.897 & 0.114 \\
& RS-VB & 9.07 & 1.10 & 0.80 & 1.02 & 0.93 & 1.10 & 0.912 & 0.104 \\
& Lasso-CV ($\lambda_{\min}$) & 9.94 & 0.31 & 51.19 & 19.81 & 0.06 & 0.31 & 0.300 & 0.077 \\
& Lasso-CV ($\lambda_{\mathrm{1se}}$) & 9.90 & 0.40 & 18.77 & 10.83 & 0.10 & 0.40 & 0.544 & 0.124 \\
\midrule
\multirow{4}{*}{0.8}
& Activation-VB & 7.65 & 1.68 & 2.15 & 1.62 & 2.35 & 1.68 & 0.772 & 0.165 \\
& RS-VB & 7.79 & 1.66 & 2.09 & 1.68 & 2.21 & 1.66 & 0.783 & 0.165 \\
& Lasso-CV ($\lambda_{\min}$) & 9.89 & 0.37 & 50.02 & 17.64 & 0.11 & 0.37 & 0.300 & 0.074 \\
& Lasso-CV ($\lambda_{\mathrm{1se}}$) & 9.79 & 0.50 & 20.49 & 9.45 & 0.21 & 0.50 & 0.509 & 0.105 \\
\midrule
\multirow{4}{*}{0.9}
& Activation-VB & 4.77 & 1.90 & 5.24 & 2.46 & 5.23 & 1.90 & 0.478 & 0.190 \\
& RS-VB & 5.08 & 1.89 & 4.93 & 2.37 & 4.92 & 1.89 & 0.509 & 0.189 \\
& Lasso-CV ($\lambda_{\min}$) & 9.50 & 0.78 & 48.86 & 16.42 & 0.50 & 0.78 & 0.292 & 0.067 \\
& Lasso-CV ($\lambda_{\mathrm{1se}}$) & 9.34 & 0.94 & 22.98 & 9.62 & 0.66 & 0.94 & 0.461 & 0.098 \\
\bottomrule
\end{tabular}
\end{table}

\begin{table}[H]
\centering
\footnotesize
\setlength{\tabcolsep}{4pt}
\renewcommand{\arraystretch}{1.0}
\caption{Mean computing time in seconds per dataset over $10$ replications. Each group varies one factor with the others fixed at $(n,d,s_0,\beta_{\min},\rho)=(200,1000,10,0.5,0)$, so this base setting appears in all four groups.}
\label{tab:runtime}
\begin{tabular}{ll*{5}{r}}
\toprule
Factor & Value & Activation-VB & RS-VB & Lasso-CV ($10^{-6}$) & Lasso-CV ($10^{-4}$) & One Lasso fit \\
\midrule
\multirow{7}{*}{$n$} & 60 & 0.052 & 0.222 & 0.82 & 0.158 & 0.0029 \\
 & 80 & 0.082 & 0.232 & 0.89 & 0.157 & 0.0111 \\
 & 100 & 0.053 & 0.272 & 1.13 & 0.180 & 0.0034 \\
 & 125 & 0.043 & 0.148 & 0.92 & 0.183 & 0.0021 \\
 & 150 & 0.032 & 0.136 & 1.00 & 0.206 & 0.0012 \\
 & 200 & 0.023 & 0.088 & 0.80 & 0.214 & 0.0012 \\
 & 300 & 0.018 & 0.062 & 4.86 & 0.931 & 0.0027 \\
\midrule
\multirow{7}{*}{$\beta_{\min}$} & 0.15 & 0.017 & 0.051 & 6.86 & 0.750 & 0.0009 \\
 & 0.20 & 0.022 & 0.064 & 5.12 & 0.658 & 0.0009 \\
 & 0.25 & 0.024 & 0.083 & 3.75 & 0.512 & 0.0022 \\
 & 0.30 & 0.035 & 0.119 & 2.97 & 0.452 & 0.0012 \\
 & 0.35 & 0.029 & 0.093 & 1.36 & 0.296 & 0.0010 \\
 & 0.40 & 0.035 & 0.093 & 2.24 & 0.348 & 0.0009 \\
 & 0.50 & 0.023 & 0.088 & 0.80 & 0.214 & 0.0012 \\
\midrule
\multirow{6}{*}{$s_0$} & 5 & 0.016 & 0.057 & 1.59 & 0.289 & 0.0012 \\
 & 10 & 0.023 & 0.088 & 0.80 & 0.214 & 0.0012 \\
 & 20 & 0.038 & 0.182 & 0.80 & 0.204 & 0.0025 \\
 & 30 & 0.077 & 0.328 & 1.92 & 0.319 & 0.0092 \\
 & 40 & 0.172 & 0.643 & 2.43 & 0.334 & 0.0200 \\
 & 50 & 0.142 & 0.635 & 3.05 & 0.399 & 0.0211 \\
\midrule
\multirow{6}{*}{$\rho$} & 0 & 0.023 & 0.088 & 0.80 & 0.214 & 0.0012 \\
 & 0.3 & 0.019 & 0.076 & 1.36 & 0.261 & 0.0015 \\
 & 0.5 & 0.024 & 0.086 & 1.02 & 0.243 & 0.0017 \\
 & 0.7 & 0.027 & 0.107 & 1.63 & 0.367 & 0.0016 \\
 & 0.8 & 0.035 & 0.141 & 1.80 & 0.413 & 0.0024 \\
 & 0.9 & 0.053 & 0.189 & 2.64 & 0.637 & 0.0034 \\
\bottomrule
\end{tabular}
\end{table}

\begin{table}[H]
\centering
\footnotesize
\setlength{\tabcolsep}{2pt}
\renewcommand{\arraystretch}{1.05}
\caption{Calibrated ($a_\pi^0=1$, $b_\pi^0=d^{1.05}-1$) and non-informative
($a_\pi^0=b_\pi^0=1$) activation priors at
$(n,d,s_0,\beta_{\min},\rho)=(200,1000,10,0.5,0)$. Entries are mean $\pm$
SD over $500$ replications. ``Exact'' is the indicator $E$ of
$\widehat S=S_0$; ``Error'' is
$\|\widehat{\boldsymbol\beta}-\boldsymbol\beta_0\|_2$, whose mean equals
$0.222$ for least squares on the true support.}
\label{tab:flat-prior}
\begin{tabular}{l*{6}{r@{${}\pm{}$}l}}
\toprule
Method & \multicolumn{2}{c}{TP} & \multicolumn{2}{c}{FP} & \multicolumn{2}{c}{FN} & \multicolumn{2}{c}{$F_1$} & \multicolumn{2}{c}{Exact} & \multicolumn{2}{c}{Error} \\
\midrule
Activation-VB, calibrated
& 9.93 & 0.30 & 0.01 & 0.09 & 0.07 & 0.30 & 0.996 & 0.017 & 0.932 & 0.252 & 0.243 & 0.097 \\
Activation-VB, $a_\pi^0=b_\pi^0=1$
& 10.00 & 0.00 & 3.46 & 2.05 & 0.00 & 0.00 & 0.859 & 0.073 & 0.044 & 0.205 & 0.530 & 0.132 \\
RS-VB
& 9.97 & 0.18 & 0.01 & 0.10 & 0.03 & 0.18 & 0.998 & 0.011 & 0.958 & 0.201 & 0.237 & 0.076 \\
Lasso-CV ($\lambda_{\min}$)
& 10.00 & 0.00 & 54.27 & 25.08 & 0.00 & 0.00 & 0.297 & 0.088 & 0.000 & 0.000 & 0.677 & 0.098 \\
Lasso-CV ($\lambda_{\mathrm{1se}}$)
& 9.99 & 0.08 & 15.92 & 11.05 & 0.01 & 0.08 & 0.598 & 0.146 & 0.002 & 0.045 & 0.757 & 0.117 \\
\bottomrule
\end{tabular}
\end{table}

\providecommand{\doi}[1]{\url{https://doi.org/#1}}

\end{document}